\documentclass[11pt,a4paper]{article}
\usepackage[utf8]{inputenc}
\usepackage[T1]{fontenc}
\usepackage{lmodern}

\usepackage{amsmath,bm,nccmath}
\usepackage{amsthm,mathrsfs,amsfonts,amssymb}
\usepackage{mathtools}

\usepackage{enumerate}
\usepackage[shortlabels]{enumitem}
\usepackage{tabularx,booktabs}
\usepackage{graphicx,epstopdf,float}
\usepackage[section]{placeins}
\usepackage{verbatim,xcolor}

\usepackage{setspace,indentfirst}
\usepackage[left=2cm,right=2cm,top=2cm,bottom=2cm]{geometry}
\usepackage[marginal]{footmisc}
\usepackage{tocloft,titlesec}
\usepackage{authblk}

\titleformat{\subsubsection}[runin]
  {\normalfont\normalsize\bfseries}{\thesubsubsection}{1em}{}

\usepackage[square,comma,sort&compress,numbers]{natbib}
\usepackage[doipre={DOI:~}]{uri}
\usepackage[backref=page]{hyperref}

\hypersetup{
  colorlinks=true,
  linktocpage=true
}
\makeatletter
\renewcommand{\@biblabel}[1]{[#1]\hfill}
\makeatother
\renewcommand*{\backref}[1]{}
\renewcommand*{\backrefalt}[4]{~~{\tiny%
    \ifcase #1 Not cited.%
          \or [Cited on page~#2.]%
          \else [Cited on pages #2.]%
    \fi%
    }}

\theoremstyle{plain}
\newtheorem{thm}{Theorem}[section]
\newtheorem{prop}[thm]{Proposition}
\newtheorem*{prop*}{Proposition}
\newtheorem{cor}[thm]{Corollary}
\newtheorem{lem}[thm]{Lemma}
\newtheorem*{lem*}{Lemma}
\newtheorem*{thm*}{Theorem}
\newtheorem{claim}[thm]{Claim}
\newtheorem*{claim*}{Claim}

\newtheorem{mthm}{Theorem}

\newtheorem*{ques*}{Question}
\newtheorem{conj}[thm]{Conjecture}
\newtheorem*{conj*}{Conjecture}

\theoremstyle{definition}
\newtheorem{rem}[thm]{Remark}
\newtheorem{defi}[thm]{Definition}
\newtheorem*{defi*}{Definition}

\newtheorem*{conv*}{Convention}

\allowdisplaybreaks
\numberwithin{equation}{section}

\renewcommand{\geq}{\geqslant}
\renewcommand{\leq}{\leqslant}

\definecolor{darkred}{rgb}{.56,0,0}

\makeatletter
\newcommand*{\rom}[1]{\expandafter\@slowromancap\romannumeral #1@}
\newcommand\primeitem{%
 \item[(\roman{enumi}\textquotesingle)]\def\@currentlabel{(\roman{enumi}\textquotesingle)}}
\newcommand\pprimeitem{%
 \item[\arabic{enumi}\textquotesingle]\def\@currentlabel{\arabic{enumi}\textquotesingle}}

\newcommand{\setword}[2]{%
  \phantomsection
  #1\def\@currentlabel{\unexpanded{#1}}\label{#2}%
}

\makeatother

\usepackage{needspace}
\theoremstyle{plain}
\definecolor{ink}{HTML}{153F4C}
\titleformat{\section}{\normalfont\Large\bfseries}{\thesection.}{.4em}{}

\NewCommandCopy{\originalbreve}{\u}
\NewCommandCopy{\originalcedilla}{\c}
\NewCommandCopy{\originalsharps}{\ss}
\renewcommand*{\u}{\TextOrMath{\originalbreve}{\mathrm{u}}}
\renewcommand*{\c}{\TextOrMath{\originalcedilla}{\mathrm{c}}}
\renewcommand*{\ss}{\TextOrMath{\originalsharps}{\mathrm{ss}}}
\newcommand{\s}{\mathrm{s}}

\newcommand{\loc}{\mathrm{loc}}
\newcommand{\symp}{\operatorname{Symp}}
\newcommand{\diff}{\operatorname{Diff}}
\newcommand{\phs}{\mathrm{PH}}
\newcommand{\epsvar}{\varepsilon}
\newcommand{\phivar}{\varphi}
\newcommand{\eps}{\epsvar}
\newcommand{\pp}{\phivar}
\newcommand{\dist}{\mathrm{dist}}

\newcommand{\dc}{\mathrm{DC}}
\newcommand{\T}{\mathbb T}\newcommand{\Z}{\mathbb Z}\newcommand{\R}{\mathbb R}
\title{\bf Saddle-center dynamics and stable ergodicity}
\author{Dongchen Li}
\date{December 23, 2026}

\begin{document}
\begingroup
\maketitle

\begin{abstract}
Let $\phs^r_\omega$ denote the space of $C^r$ partially hyperbolic symplectic diffeomorphisms of a closed connected symplectic manifold $(M,\omega)$. We show that if $f\in\phs^r_\omega$ has a saddle-center periodic point whose rank equals the center dimension and accessibility holds uniformly near $f$, then $f$ has a $C^1$-neighborhood $\mathcal O$ such that, for some integer $r'=r'(f)\geq 2$, maps with the $C^{r'}$-stable Kolmogorov property are $C^\infty$-dense in $\mathcal O\cap\phs^\infty_\omega$. In particular, maps in $\phs^\infty_\omega$ with the $C^\infty$-stable Kolmogorov property are $C^1$-dense in $\phs^1_\omega$.
We use homoclinic dynamics near the saddle-center to obtain a quantitative estimate for the density of bi-essentially saturated sets at a point on a KAM torus. Accessibility then allows us to propagate this estimate throughout the manifold to establish the Kolmogorov property and hence ergodicity.
\end{abstract}



\tableofcontents

\par\Needspace{5\baselineskip}
\section{Introduction}\label{sec:main}

In this paper, we show that the space of partially hyperbolic symplectic diffeomorphisms contains a $C^1$-open dense subset in which every $C^\infty$ map $f$ can be $C^\infty$-approximated by maps with the $C^r$-stable Kolmogorov property, where the integer $r\geq 2$ may depend on $f$. Since the Kolmogorov property implies ergodicity, the approximating maps are in particular $C^r$-stably ergodic with respect to the Liouville measure. 
Here \emph{$C^r$-stability} means that the property holds for the map itself and for all symplectic diffeomorphisms sufficiently $C^r$-close to it.

Our original motivation was the problem of stable ergodicity. 
Much of the early work on stable ergodicity concerned volume-preserving diffeomorphisms of a closed, connected Riemannian manifold $M$, where perturbations are taken within the volume-preserving class. In the 1960s, Anosov~\citep{Ano:67} established  the existence of   a large class of $C^2$-stably ergodic maps, namely the $C^2$ volume-preserving Anosov diffeomorphisms. In 1994, Grayson, Pugh and Shub~\citep{GraPugShu:94} gave the first non-Anosov example of $C^2$-stable ergodicity. Pugh and Shub~\citep{PugShu:00} then formulated the following conjecture, which has guided much of the subsequent work on stable ergodicity.

\begin{conj}\label{conj:ps}
In the space of $C^2$ partially hyperbolic volume-preserving diffeomorphisms of $M$, the $C^2$-stably ergodic maps form an open dense subset.
\end{conj}

A diffeomorphism $f$ is called \emph{partially hyperbolic} if the tangent bundle $TM$ admits a $Df$-invariant dominated splitting $E^{\s}\oplus E^{\c}\oplus E^{\u}$, where $E^{\s}\neq 0$ is uniformly contracted and $E^{\u}\neq 0$ is uniformly expanded. For all sufficiently large iterates, any contraction along $E^{\c}$ is weaker than that along $E^{\s}$, and any expansion along $E^{\c}$ is weaker than that along $E^{\u}$. As Pugh and Shub explained in~\citep{PugShu:00}, the motivation for considering this class of maps is to understand how far one can weaken the Anosov  property, i.e., uniform hyperbolicity, and still obtain stable ergodicity.

Conjecture~\ref{conj:ps} was proved for $\dim E^{\c}=1$ by F.~Rodr\'iguez Hertz, M.~A.~Rodr\'iguez Hertz and Ures~\citep{RodRodUre:08}. 
For arbitrary center dimension, Leguil and Zhang~\citep[Theorem~A]{LegZha:20} obtained $C^r$-density of stable ergodicity in a $C^1$-neighborhood of certain strongly pinched partially hyperbolic diffeomorphisms, for every $r\geq 2$, including $r=\infty$. A $C^1$ version of the conjecture was proved in full generality by Avila, Crovisier and Wilkinson~\citep{AviCroWil:21}. Namely, for any $r>1$, ergodicity holds on a $C^1$-open dense subset of the space of $C^r$ partially hyperbolic volume-preserving diffeomorphisms of $M$. For a detailed account of the history of this problem, see~\citep{BurPugShuWil:01} and~\citep[Sections~1 and~2]{AviCroWil:21}.

Since every symplectic diffeomorphism preserves the Liouville measure, it is natural to consider the same problem in the symplectic setting.  
In their seminal work~\citep{AviBocWil:09}, Avila, Bochi and Wilkinson developed the theory of \emph{nonuniform center bunching} and proved that ergodicity is $C^1$-generic among symplectic diffeomorphisms admitting a partially hyperbolic splitting with nontrivial center. They also raised the following question.

\begin{ques*}
Does ergodicity hold on a $C^1$-open dense subset of this space?
\end{ques*}

By combining their theory of nonuniform center bunching with KAM theory, we obtain a partial answer to this question, with stability understood in the $C^r$ topology for some finite $r\geq 2$ that may depend on the map.

\subsection{Main results}\label{sec:mainresults}

Let $(M,\omega)$ be a closed, connected symplectic manifold of dimension $d$ with normalized Liouville measure $m$ given by $dm= (\int_M\omega^{d/2})^{-1}\cdot \omega^{d/2}$.
For $r\in\{1,2,\ldots,\infty\}$, write $\symp^r(M)$ for the $C^r$ diffeomorphisms preserving $\omega$.
We write $\phs^r_\omega(M)$ for the partially hyperbolic maps in $\symp^r(M)$.

Recall that the \emph{Pinsker $\sigma$-algebra} of an $m$-preserving diffeomorphism $f$ of $M$ consists of all measurable sets $A\subset M$ satisfying
$$
 \lim_{n\to\infty}\frac{1}{n}
 H_m\!\left(\bigvee_{j=0}^{n-1}f^{-j}\{A,M\setminus A\}\right)=0,
$$
where  $H_m(\xi):=-\sum_{B\in\xi}m(B)\log m(B)$ denotes the entropy of a finite measurable partition $\xi$, with $0\log 0=0$. In particular, every $f$-invariant measurable set belongs to the Pinsker $\sigma$-algebra of $f$. We say that $f$ has the \emph{Kolmogorov property}, or \emph{$K$-property}, if its Pinsker $\sigma$-algebra is trivial modulo $m$, i.e., if $m(A)\in\{0,1\}$ for every  $A$ in this $\sigma$-algebra. We say that $f\in\symp^r(M)$ has the \emph{$C^r$-stable $K$-property} if $f$ and all symplectic diffeomorphisms sufficiently $C^r$-close to it have the $K$-property with respect to $m$.

\begin{mthm}\label{thmmain:density}
There is a $C^1$-open dense set $\mathcal U\subset\phs^1_\omega(M)$ such that $\mathcal U\cap\phs^\infty_\omega(M)$ contains a $C^\infty$-dense subset $\mathcal U'$ in which every map $g$ has the $C^r$-stable $K$-property for some integer $r=r(g)\ge2$. 
\end{mthm}

In particular, $\phs^1_\omega(M)$ contains a $C^1$-dense set of maps in $\phs^\infty_\omega(M)$ with the $C^\infty$-stable $K$-property. Indeed, since the $C^\infty$ maps in $\mathcal U$ are $C^1$-dense in $\phs^1_\omega(M)$ by symplectic smoothing \cite{Zeh:77}, the set  $\mathcal U'$ is $C^1$-dense.
For each $g\in\mathcal U'$, its $C^{r(g)}$ neighborhood of maps with the $K$-property then restricts to a $C^\infty$ neighborhood in $\phs^\infty_\omega(M)$.

By Theorem~\ref{thmmain:density}, every $g\in\mathcal U'$ is $C^{r(g)}$-stably ergodic, since the $K$-property implies mixing of all orders and hence ergodicity (see e.g. \citep[Corollary to~15.2]{Rok:67}). 
The results of  \citep{DolWil:03,BurWil:10} imply that stable ergodicity is $C^1$-dense among the center-bunched maps in $\phs^r_\omega(M)$ for $r\geq 2$. For maps  in $\phs^r_\omega(M)$ with two-dimensional center, it was established in~\citep{HorSam:17} that stable ergodicity is $C^r$-dense, under some additional assumptions.
Recently, Wilkinson~\citep{Wil:26} reported on joint work in progress with Avila and Crovisier towards $C^1$-density of $C^r$-stable ergodicity in $\phs^r_\omega(M)$ for a fixed sufficiently large $r$. 

The following refinement of Theorem~\ref{thmmain:density} shows that, for a fixed center dimension, $r$ can be chosen locally uniformly.
For $k\ge 1$, we denote by $\phs^r_{\omega,2k}(M)\subset \phs^r_\omega(M)$ the subspace of maps admitting  a partially hyperbolic splitting with $\dim E^\c=2k$; this   dimension need not  be minimal.

\begin{mthm}\label{thmmain:general}
For each $k\geq 1$, there exists a  $C^1$-open  dense set $ \mathcal{V}_{2k}\subset\phs^1_{\omega,2k}(M)$ such that every map in $ \mathcal{V}_{2k}$ has a $C^1$-open neighborhood  $\mathcal O\subset\mathcal V_{2k}$  
and an integer $r=r(\mathcal O)\geq 2$ such that $\mathcal O\cap\phs^\infty_{\omega,2k}(M)$ contains a $C^\infty$-dense subset $\mathcal O'$ consisting of maps with the $C^r$-stable $K$-property.
\end{mthm}

By symplectic smoothing~\citep{Zeh:77}, for every integer $s\geq r(\mathcal O)$, the maps with the $C^s$-stable $K$-property form a $C^s$-open dense subset of $\mathcal O\cap\phs^s_{\omega,2k}(M)$.

Recall that in a partially hyperbolic splitting, the bundles $E^{\s}$ and $E^{\u}$ are uniquely integrable to the stable and unstable foliations, respectively~\citep[Chapter~5]{HirPugShu:77}. We choose $\mathcal O$ so that the maps in it are uniformly accessible in the following sense. There exist $L\in\mathbb N$ and $\delta>0$ such that, for every $g\in\mathcal O$ and every $x,y\in M$, one can join $x$ to $y$ by at most $L$ arcs, each of which has length at most $\delta$ and is contained in a stable or unstable leaf of $g$. See Lemma~\ref{lem:access} for details. Theorem~\ref{thmmain:general} is proved in Section~\ref{sec:global},  and we  sketch its proof in Section~\ref{sec:proofoutline}.

We now use Theorem~\ref{thmmain:general}  to prove Theorem~\ref{thmmain:density}.
Recall that a diffeomorphism $f$ is \emph{Anosov} if $TM$ admits a continuous
$Df$-invariant splitting $TM=E^{\s}\oplus E^{\u}$ such that $Df$
uniformly contracts $E^{\s}$ and uniformly expands $E^{\u}$. Note that   every Anosov map admits a partially hyperbolic splitting with a trivial center. 

\begin{proof}[Proof of Theorem~\ref{thmmain:density}]
Denote $\mathrm{AS}^r=\{f\in \symp^r(M) \text{ is Anosov}\}$ and let $\mathcal{V}_{2k}$ be given by Theorem~\ref{thmmain:general}.
Take $\mathcal U= \mathrm{AS}^1 \cup \bigcup_k \mathcal{V}_{2k}$.  
By the persistence of dominated splitting, $\mathcal U$ is $C^1$-open in $\phs^1_\omega(M)$. Since  every non-Anosov map in $\phs^1_\omega(M)$ belongs to $\phs^1_{\omega,2k}(M)$ for some $k\geq 1$ by \cite{BocVia:04} (see Section~\ref{sec:global} for details), the set $\mathcal U$ is  $C^1$-dense in $\phs^1_\omega(M)$ by Theorem~\ref{thmmain:general}.
Let $\mathcal U'\subset \mathcal U\cap\phs^\infty_\omega(M)$ be the subset consisting of  maps with the $C^r$-stable $K$-property for some finite $r\geq 2$.
By~\cite{BriPes:74} and the $C^1$-openness of the
Anosov property, we have $\mathrm{AS}^\infty\subset\mathcal U'$
with $r=2$.
By Theorem~\ref{thmmain:general}, $\mathcal U'\cap\mathcal V_{2k}$ is $C^\infty$-dense in $\mathcal V_{2k}\cap\phs^\infty_\omega(M)$. Since 
$$\mathcal U\cap\phs^\infty_\omega(M)= \mathrm{AS}^\infty\cup \bigcup_k (\mathcal V_{2k}\cap\phs^\infty_\omega(M)),$$
the set $\mathcal{U}'$ is $C^\infty$-dense in $\mathcal U\cap\phs^\infty_\omega(M)$. 
\end{proof}

\subsection{Outline of the proof of Theorem~\ref{thmmain:general}}\label{sec:proofoutline}

 The first step is to reduce the non-Anosov case to Theorem~\ref{thm:minimal}, which concerns maps of constant minimal center rank (see Section~\ref{sec:reduction}). Denote this rank by $2k$, with $k\geq 1$. We may then work in a nonempty $C^1$-open set $\mathcal O$ in which accessibility holds uniformly and every map has a saddle-center of rank $2k$, defined as follows.

\begin{defi}[Saddle-center periodic points]\label{defi:saddlecenter}
A periodic point $p$ of a symplectic diffeomorphism $f$  is called a \emph{saddle-center of rank $2k$} if it has  $2k$ simple and nonreal center multipliers $e^{\pm 2\pi i\alpha_j}$, $j=1,\ldots,k$, with
$\alpha_j\in\mathbb R/\mathbb Z$, while half of the remaining $d-2k$ multipliers lie outside the unit circle and half inside. 
The rotation vector $\alpha=(\alpha_1,\ldots,\alpha_k)$ is
\emph{nonresonant} if
$$
h\cdot\alpha\notin\mathbb Z
\qquad\text{for every } h\in\mathbb Z^k\setminus\{0\}.
$$
\end{defi}

Fix a Diophantine exponent $\tau>k+1$ to be specified later. Take any smooth $f\in\mathcal O$ and let $p$ be such a saddle-center of $f$. By an arbitrarily $C^\infty$-small symplectic perturbation, we make the rotation vector of $p$ nonresonant and obtain a $2k$-dimensional center disk $\mathbb D$ through $p$ on which the return map is integrable and satisfies the twist condition (see Section~\ref{sec:sclocal}).

Denote by $g$ the map obtained after a further arbitrarily $C^\infty$-small symplectic perturbation. We then fix a frequency box $\Omega^-\subset\mathbb R^k$ and denote by $\Omega^-_{c,\tau}$ the subset of $(c,\tau)$-Diophantine frequencies. For every sufficiently small $c>0$, the $k$-dimensional KAM tori parametrized by these frequencies persist for every symplectic diffeomorphism $h$ sufficiently $C^r$-close to $g$, where $r=r(k,\tau)$ (see Lemma~\ref{lem:kam-pair}). Although KAM tori are usually associated with obstructions to ergodicity, here we use them to establish stable ergodicity.

Fix such an $h$. By~\cite[Proposition~5.1]{BriPes:74}, every set in the Pinsker $\sigma$-algebra of $h$ is \emph{bi-essentially saturated}, i.e., it coincides up to a set of zero volume both with a union of stable leaves and with a union of unstable leaves (see Definition~\ref{def:bisat}). For any bi-essentially saturated measurable set $A$, denote by $\hat A$ the set of its density points in $M$.
The key step is to show that there exists a constant $i(A)\in\{0,1\}$ such that $\mathbf1_{\hat A}(x)=i(A)$ for almost every frequency in $\Omega^-_{c,\tau}$ and almost every $x$ on the corresponding KAM torus  (see Lemma~\ref{lem:torusval}). 
The difficulty here is that a set in the Pinsker $\sigma$-algebra need not be invariant. To overcome this difficulty, we use a homoclinic connection to $\mathbb D$ to pair KAM tori (see Sections~\ref{sec:connection}--\ref{sec:persistence}).
Using nonuniform center bunching, we show that the   identity $\mathbf1_{\hat A}(x)=i(A)$ holds almost everywhere on  the local unstable leaves through these KAM tori (see Proposition~\ref{prop:indicator}).

We can now fix a point $x_*$ on a KAM torus of suitably chosen frequency $\rho_*\in\Omega^-_{c,\tau}$. Denote by $B(x_*, r)$ the ball centered at $x_*$ with radius $r$; similarly for $B(\rho_*,s)$.
By absolute continuity of the stable foliation, the proportion of points $x$ in $B(x_*, r)$ for which $\mathbf1_{\hat A}(x)\ne i(A)$ is controlled by the proportion of frequencies outside $\Omega^-_{c,\tau}$ in $B(\rho_*,s)$, with some $s$ comparable to $r$ (see~\eqref{eq:torusvol:1}). By taking $\tau$ sufficiently large, we can make both proportions tend to zero as fast as any given power of the radius (see Lemma~\ref{lem:torusvol}).
In other words, we obtain a quantitative estimate for the rate at which the relative volume of $A$ in $B(x_*,r)$ tends to $i(A)$ as $r\to 0$.

Finally, uniform accessibility allows us to propagate this density estimate throughout the manifold. A sufficiently high initial rate of decay ensures that $\mathbf1_{\hat A}=i(A)$ almost everywhere on $M$ (see Lemma~\ref{lem:ergodicity}). Thus every bi-essentially saturated set has zero or full volume. In particular, $h$ has the $K$-property. Since $h$ is arbitrary, we obtain the $C^r$-stable $K$-property for $g$.

\subsection{Large ergodic components}

The dependence of $r$ on the neighborhood $\mathcal O$ in Theorem~\ref{thmmain:general} arises in the last step of the proof outlined in Section~\ref{sec:proofoutline}, where we need to propagate the density estimate to the whole manifold. Indeed, the required initial rate of decay depends on the uniform bound on the number of local leaves connecting two points of $M$ and on the common H\"older exponent of the holonomies along these leaves (see Lemma~\ref{lem:access}). These two quantities determine how large we need to take the Diophantine exponent $\tau$, which in turn determines the regularity required for the persistence of the KAM tori.

However, if we only require the $K$-property on an invariant set of volume arbitrarily close to one, the required regularity can be chosen independently of $\mathcal O$. To illustrate this point, it suffices to consider ergodicity, and we restrict ourselves to this case for simplicity (see Remark~\ref{rem:kcomp}). Here, an ergodic component is an invariant measurable set $Y$ of positive volume such that $m|_Y/m(Y)$ is ergodic.

\begin{mthm}\label{thmmain:mass}
For each $k\geq 1$, there exists an integer $s(k)\geq 2$ such that the neighborhoods $\mathcal O$, the integers $r=r(\mathcal O)$ and the dense subsets $\mathcal O'$ in Theorem~\ref{thmmain:general} can be chosen with the following additional property.
Given $g\in\mathcal O'$ and $\eps>0$, every symplectic diffeomorphism $h$ sufficiently $C^{s(k)}$-close to $g$ has an ergodic component $Y_h$  with $m(Y_h)>1-\eps$.
\end{mthm}

For each $\eps>0$, the proof of Proposition~3.1 in~\citep{AviBocWil:09} already gives a $C^1$-dense set of maps having an ergodic component of volume greater than $1-\eps$. In Theorem~\ref{thmmain:mass}, the map $g$ is fixed independently of $\eps$, and the same estimate holds for all sufficiently $C^{s(k)}$-close maps.

Without assuming accessibility, the local part of our argument gives the following result.

\begin{mthm}\label{thmmain:local-box}
For each $k\geq 1$, there exists an integer $s(k)\geq 2$ such that every map  in $\phs^\infty_{\omega,2k}(M)$ having a saddle-center of rank $2k$ can be $C^\infty$-approximated by maps $g\in\phs^\infty_{\omega,2k}(M)$ with the following property.
The map $g$ has an ergodic component $Y_g$ satisfying $m(U\setminus Y_g)=0$ for some nonempty open set $U\subset M$. Moreover, given $\eps>0$, every symplectic diffeomorphism $h$ sufficiently $C^{s(k)}$-close to $g$ has an ergodic component $Y_h$ with $m(U\cap Y_h)>(1-\eps)m(U)$.
\end{mthm}

The proofs of these two theorems are given in Section~\ref{sec:components}. For a related use of KAM theory and scattering maps in the study of ergodicity on normally hyperbolic laminations, see~\citep[Theorem~$\mathrm{A}'$]{Par:26}.

\noindent\textbf{Acknowledgments.} I thank Artur Avila, Jinxin Xue and Zhiyuan Zhang for bringing the stable ergodicity problem to our attention while Dmitry Turaev and I were preparing the paper~\citep{LiTur:26}. I am grateful to Dmitry Turaev for enlightening discussions on the dynamics near a saddle-center. The research was supported by the Science Fund Program for Excellent
Young Scientists (Overseas) and the New Cornerstone Science Foundation.

\noindent\textbf{AI use declaration.} My original manuscript concerned stable ergodicity for maps with a two-dimensional center.  In revising it, I used ChatGPT and Codex (OpenAI)  to check computations and improve the exposition. These tools supplied arguments for Lemmas~\ref{lem:access} and~\ref{lem:holonomy} and identified the KAM parametrization result used in Lemma~\ref{lem:kam-pair}(i), which allows the original argument to carry over essentially unchanged to centers of arbitrary even dimension.  They also pointed out that Lemma~\ref{lem:torusval}, originally stated only for invariant sets, extends to bi-essentially saturated sets. This allowed me to strengthen the conclusions of Theorems~\ref{thmmain:density} and~\ref{thmmain:general} from stable ergodicity to the stable $K$-property.

\par\Needspace{5\baselineskip}

\section{Dynamics near a saddle-center}\label{sec:transition}

In this section we start with a  saddle-center of a map in $\phs^\infty_\omega(M)$. By arbitrarily $C^\infty$-small  perturbations, we construct an invariant center disk with a non-degenerate twist and a homoclinic connection whose departure and arrival frequencies vary independently. The construction requires no accessibility assumption.

\subsection{Local dynamics}\label{sec:sclocal}

\begin{lem}\label{lem:radial}
Suppose that $f\in \phs^\infty_\omega(M)$ has a $2k$-dimensional symplectic center bundle $E^\c$ and a saddle-center $p$ of rank $2k$ with least period $n_p$ and rotation vector $\alpha$ (see Definition~\ref{defi:saddlecenter}). For any integer $r'\geq 3$, there exists  a perturbed 
$g\in \phs^\infty_\omega(M)$ arbitrarily $C^{r'}$-close to $f$, where the perturbation is supported near $p$ with $g=f$ on the orbit of $p$, such that $p$ becomes a saddle-center with a non-resonant rotation vector $\alpha_g$ and the  map $ T_g= g^{n_p}$
preserves a closed $C^\infty$ symplectic disk $\mathbb D$ of dimension $2k$,
centered at $p$ and tangent to $E^\c(p)$. In suitable Darboux coordinates $(x_1,y_1,\ldots,x_k,y_k)$ on $\mathbb D$ where $p=0$ and $z_j=x_j+i y_j$, the restriction $T_g|_\mathbb{D}$ is given by
\begin{equation}\label{eq:radial:1}
  ( T_g|_\mathbb{D}(z))_j=e^{2\pi i\rho_j(I)}z_j,
    \qquad I_j=\frac{|z_j|^2}{2},\qquad j=1,\ldots,k,
\end{equation}
where $\rho(I)=(\rho_j(I))_{j=1}^k=\nabla P(I)$ for a real polynomial
$P$ satisfying 
$$\det D^2P(0)\neq 0,\qquad
\rho(0)  \equiv\alpha_g\pmod{\mathbb Z^k}.$$ 
\end{lem}

The proof is given in Appendix~\ref{app:proof}. We use local Hamiltonian perturbations similar to those in \cite[proof of Lemma~6.9]{LiTur:26} to adjust the rotation vector and obtain a non-degenerate twist. We then modify a generating function as in \cite[proof of Theorem~1.7]{BerTur:25} to make the  map $T_g$ on the center disk exactly integrable.

Let $h\in\phs^1_\omega(M)$ and fix a partially hyperbolic splitting $TM=E^{\s}\oplus E^{\c}\oplus E^{\u}$. For $x\in M$, let \(W^{\s}(x;h)\) and \(W^{\u}(x;h)\) denote the stable and unstable manifolds through $x$ tangent to $E^{\s}$ and $E^{\u}$, respectively. 
We denote by  $W^{\s/\u}_{\loc}(x;h)$ the local stable/unstable invariant manifold, which is a small open disk about $x$ in $W^{\s/\u}(x;h)$.  We omit $h$ when the map is clear.

\begin{lem}\label{lem:extension}
Let $g,p,\mathbb D$ be as in Lemma~\ref{lem:radial} and
put $T_g=g^{n_p}$. Work in any $C^\infty$ chart centered at $p$ in which
$\mathbb D$ lies in the plane $\widehat{\mathbb D}=\R^{2k}\times\{0\}$.
For every integer $\ell\geq 3$, after shrinking $\mathbb D$ to a
smaller $T_g$-invariant disk about $p$, the following hold.
\begin{enumerate}[label=\textup{(\roman*)},nosep]
\item\label{it:extension-rates}
There exists $\widehat T\in\diff^\infty(\R^d)$ preserving $\widehat{\mathbb D}$ such that
\begin{itemize}[nosep]
\item  
$\widehat T=T_g$ on $U$ and $\widehat T =DT_g(0)$ on $\R^d\setminus V$ for some bounded open sets $U,V\subset\R^d$ with
$\mathbb D\subset U$ and $\overline U\subset V$,
\item  on $\widehat{\mathbb D}$ there is a continuous
$D\widehat T$-invariant splitting
$
\widehat E^{\s}\oplus T\widehat{\mathbb D}\oplus\widehat E^{\u}
$
which coincides on $\mathbb D$ with
$E_g^{\s}\oplus E_g^{\c}\oplus E_g^{\u}$, and
\item For some norm on $\R^d$ and constants $0<\lambda<1<\mu$,
the following bounds hold uniformly on $\widehat{\mathbb D}$:
\begin{equation}\label{eq:ext:1}
\begin{aligned}
\|D\widehat T|_{\widehat E^{\s}}\|\leq\lambda,
\qquad \|D\widehat T^{-1}|_{\widehat E^{\u}}\|\leq\lambda,\qquad
\|D\widehat T^{\pm1}|_{T\widehat{\mathbb D}}\|\leq\mu,
\qquad \lambda\mu^{\ell+2}<1.
\end{aligned}
\end{equation}
\end{itemize}
\item\label{it:extension-sheets}
For each $\sigma\in\{\s,\u\}$, the local manifolds of $\widehat T$ can be chosen so that
$$
W^\sigma_{\loc}(q;g)=W^\sigma_{\loc}(q;\widehat T)
=:W^\sigma_{\loc}(q),
\qquad q\in\mathbb D.
$$
The \emph{local saturation} $\mathcal L^\sigma$ and its projection $\pi^\sigma$
defined by
\begin{equation}\label{eq:ext:2}
\mathcal L^\sigma=\bigcup_{q\in\mathbb D}W^\sigma_{\loc}(q),
\qquad
\pi^\sigma(x)=q\quad\text{for }x\in W^\sigma_{\loc}(q)
\end{equation}
are of class $C^{\ell-2}$, and
$\pi^\sigma\colon\mathcal L^\sigma\to\mathbb D$ is a submersion.
\end{enumerate}
\end{lem}

\begin{proof}
By \eqref{eq:radial:1}, the derivative $DT_g(p)|_{T_p\mathbb{D}}$ preserves an inner product on $T_p\mathbb D$, in which it and its inverse have norm 1. This together with the partial hyperbolicity allows us to choose an inner product on \(\mathbb R^d\) and $0<\lambda<1$ such that, for the given $\ell$, all the inequalities in \eqref{eq:ext:1} hold strictly for $T_g$ at $p$ whenever $1<\mu<\lambda^{-1/(\ell+2)}$.

Take a smooth cut-off function $\chi$ supported in the unit ball and
equal to 1 on the concentric  ball with $1/2$ radius. Set
$$
\widehat T(x)=DT_g(0)x+\chi(x/t)\bigl(T_g(x)-DT_g(0)x\bigr)
$$
inside the ball of radius $t$, and extend by $DT_g(0)x$ outside.
Since $T_g(x)-DT_g(0)x=O(|x|^2)$, we have
$\|D\widehat T-DT_g(0)\|_\infty=O(t)$.
Thus, for small $t$, $\widehat T$ is a diffeomorphism preserving
$\widehat{\mathbb D}$. As $t\to 0$, the stable and unstable bundles obtained by the graph
transform converge uniformly on $\widehat{\mathbb D}$ to the constant
spaces $E_g^{\s}(p)$ and $E_g^{\u}(p)$, respectively. Since
$D\widehat T$ converges uniformly to $DT_g(p)$, the discussion in the first paragraph then implies  \eqref{eq:ext:1}.

By \eqref{eq:radial:1}, we can choose a smaller invariant disk
inside the ball of radius $t/2$. Along this disk, $T_g$ and $\widehat T$
have the same derivative, so their dominated splittings coincide by
uniqueness for fixed bundle dimensions \cite[Section~4.1]{BocVia:04}.

By \eqref{eq:ext:1}, normal hyperbolicity gives
$C^{\ell-2}$ local fiber coordinates over the disk
\cite[Section~2.1 and Theorem~23]{DelDelSea:08}, in which $\pi^\sigma$
is the projection onto the base. Since $\mathbb D$ is $T_g$-invariant, the  $T_g$-orbit of each
$x\in\mathbb D$ lies in the open set $U$ where $\widehat T=T_g$.
By the uniqueness of the local strong manifolds along this orbit,
up to shrinking them, we have
$$
W^\sigma_{\loc}(q;\widehat T)
=W^\sigma_{\loc}(q;T_g)
=W^\sigma_{\loc}(q;g),
\qquad \sigma\in\{\s,\u\}.
$$
The last equality holds because $T_g=g^{n_p}$.
\end{proof}

\begin{cor}\label{cor:hatT}
Let $g,\mathbb{D},\ell,\hat T$ and $U$ be as in   Lemma~\ref{lem:extension}.
The following hold  for every symplectic diffeomorphism $h$ sufficiently $C^r$-close to $g$
with $r\geq\ell$.
\begin{itemize}[nosep]
\item There exists   $\widehat T_h\in\diff^r(\R^d)$
that coincides with $T_h:=h^{n_p}$ on $U$ and is $C^r$-close to $\widehat T$ such that the plane $\widehat{\mathbb D}$ has a unique nearby $\widehat T_h$-invariant continuation $\widehat{\mathbb D}_h$.
\item Let $\mathbb D_h\subset\widehat{\mathbb D}_h\cap U$ be the graph over $\mathbb{D}$.  For $\sigma\in\{\s,\u\}$,  the local saturation $\mathcal L_h^\sigma$ over $\mathbb D_h$ and its
projection $\pi_h^\sigma$, defined as in \eqref{eq:ext:2}, converge in $C^1$ on compact sets   to $\mathcal L^\sigma$ and $\pi^\sigma$, respectively, as $h\to g$ in $C^r$.
\item If $\Sigma\subset\mathbb D_h$ is compact and $T_h$-invariant, then for
every $x\in\Sigma$ and $\sigma\in\{\s,\u\}$, the local leaves can be chosen so that
\begin{equation}\label{eq:hatT:1}
T_x\mathbb D_h=E_h^{\c}(x),\qquad
W^\sigma_{\loc}(x;\widehat T_h)
=W^\sigma_{\loc}(x;T_h)
=W^\sigma_{\loc}(x;h).
\end{equation}
\end{itemize}
\end{cor}

\begin{proof}
Use the cut-off function of Lemma~\ref{lem:extension} to extend
$T_h|_U$, keeping the same linear map outside $V$.
The uniform estimates \eqref{eq:ext:1} give normal hyperbolicity
of $\widehat{\mathbb D}$. The persistence theorem gives the invariant graph
and the $C^1$ convergence of its local fiber charts
\cite[Theorem~23]{DelDelSea:08}.

To prove the last item, note that $\widehat T_h=T_h$ in $U$ and $\Sigma\subset \mathbb{D}_h\subset U$. Arguing as in the proof of Lemma~\ref{lem:extension},
uniqueness of the dominated splitting 
gives the first equality in \eqref{eq:hatT:1}, and uniqueness of the local stable and
unstable manifolds gives the second. The last equality follows from $T_h=h^{n_p}$.
\end{proof}

The following exactness lemma will be used to obtain the persistent KAM tori on $\mathbb{D}_h$.

\begin{lem}\label{lem:exactness}
Let $h$ and $\mathbb D_h$ be as in Corollary~\ref{cor:hatT}.
Let $V_1\Subset V_2\subset\operatorname{int}\mathbb D_h$ be coordinate balls
such that $T_h(\overline{V_1})\subset V_2$.
The  form $\omega|_{V_2}$ is exact, and, for every  primitive $\xi_h$,
there exists a function $S_h\colon V_1\to\R$ such that
\begin{equation}\label{eq:exact:1}
 (T_h|_{V_1})^*\xi_h-\xi_h|_{V_1}=dS_h.
\end{equation}
\end{lem}

\begin{proof}
Since $V_2$ is a ball, $H^2_{\mathrm{dR}}(V_2)=0$, so the closed form
$\omega|_{V_2}$ admits a primitive $\xi_h$.
Since $T_h=h^{n_p}$ preserves $\omega$, we have
$$
 d\bigl((T_h|_{V_1})^*\xi_h-\xi_h|_{V_1}\bigr)
 =(T_h|_{V_1})^*(\omega|_{V_2})-\omega|_{V_1}=0.
$$
As $H^1_{\mathrm{dR}}(V_1)=0$, this closed one-form is exact, which gives
equation~\eqref{eq:exact:1}.
\end{proof}
	
\subsection{Homoclinic connections}\label{sec:connection}

In the setting of Lemma~\ref{lem:radial}, $T_g$ preserves each torus of constant action in $\mathbb D$. To connect different tori, we find orbit segments connecting local unstable and  local stable leaves through the tori. 
We formulate the construction for both $\mathbb D$ and more general families of invariant tori. In the setting of Lemma~\ref{lem:radial}, put $\Lambda=\mathbb D$ and let $n_p$ be the least period of $p$. More generally, let $\Lambda$ be a compact $2k$-dimensional union of $k$-tori in a symplectic action--angle domain, and suppose that $g\in\phs^\infty_\omega(M)$ satisfies $g^{n_p}(\Lambda)=\Lambda$ for some positive integer $n_p$. In this case, assume also that $T_x\Lambda=E_g^{\c}(x)$ for every $x\in \Lambda$ and that $\dim E_g^{\s}=\dim E_g^{\u}$. In both cases, write $T=T_g=g^{n_p}\colon M\to M$.

Define $\mathcal L^{\s/\u}$ and $\pi^{\s/\u}$ by \eqref{eq:ext:2} with $\Lambda$ in place of $\mathbb D$. We require the saturations to be $C^1$ and the projections to be $C^1$ submersions. For $\Lambda=\mathbb D$, these properties follow from Lemma~\ref{lem:extension} by taking $\ell\geq 3$.
In either case, the \emph{orbit of $\Lambda$} under $g$ is $\bigcup_{i=0}^{n_p-1}g^i(\Lambda)$.

A point in $\Lambda$ is \emph{regular} if the action map $I=(I_1,\ldots,I_k)$ has rank $k$ there. By an open box in $\mathbb R^k$ we mean a product of $k$ bounded open intervals. Fix an open box $\mathcal{I}$ of regular values of the action map $I$ such that, in action--angle coordinates on the corresponding subset of $\operatorname{int}\Lambda$,
\begin{equation}\label{eq:conn:1}
 T(I,\pp)=(I,\pp+\rho(I)),\qquad
 (I,\pp)\in\mathcal I\times\mathbb T^k,\qquad
 \det D\rho(I)\ne 0.
\end{equation}
Here $\rho\colon\mathcal I\to\mathbb R^k$ is the frequency map of $T$. On the torus with action $I$, the action of $T$ changes the angles by $\rho(I)$ modulo $\mathbb Z^k$. For $\Lambda=\mathbb D$, $\rho=\nabla P$ by \eqref{eq:radial:1}. Since $\det D\rho(0)\ne 0$, there exists $\delta>0$ such that $D\rho(I)=D^2P(I)$ is invertible for every $I\in(0,\delta)^k$, and we take $\mathcal I\subset(0,\delta)^k$.

\begin{defi}[Homoclinic connections]\label{def:connection}
For $q_-,q_+\in \Lambda$, a \emph{homoclinic connection to $\Lambda$} (or simply a \emph{connection}) of length $j$ with feet $q_-,q_+$ is an orbit segment $w,T(w),\ldots,z=T^j(w)$, $j\geq 1$, disjoint from the orbit of $\Lambda$, such that
$$
 w\in W^{\u}_{\loc}(q_-)\cap \mathring{\mathcal L}^{\u},\qquad 
 z\in W^{\s}_{\loc}(q_+)\cap \mathring{\mathcal L}^{\s},
$$
where the circle denotes the relative interior. We call $q_-=\pi^{\u}(w)$ and $q_+=\pi^{\s}(z)$ the \emph{departure foot} and the \emph{arrival foot}, respectively.
\end{defi}

\begin{lem}\label{lem:connection}
For every nonempty open box $J\subset\mathcal I$, there exists a homoclinic connection with feet $q_-,q_+$ such that
\begin{equation}\label{eq:conn:2}
 I(q_-),\,I(q_+)\in J.
\end{equation}
\end{lem}

\begin{proof}
Take $q\in\operatorname{int}\Lambda$ with $I(q)\in J$. Along $\Lambda$ we have
$$
 T_x\mathcal L^{\s/\u}
 =E_g^{\c}(x)\oplus E_g^{\s/\u}(x),\qquad x\in \Lambda.
$$
By continuity, taking the local stable and unstable leaves sufficiently short, we have $E_g^{\s}(x)$ complementary to $T_x\mathcal L^{\u}$ on $\mathcal L^{\u}$ and $E_g^{\u}(x)$ complementary to $T_x\mathcal L^{\s}$ on $\mathcal L^{\s}$.

Choose $x_0\in W^{\u}_{\loc}(q)$ close to $q$ and away from the orbit of $\Lambda$. The local  stable leaf through $x_0$ meets $\mathcal L^{\u}$ transversely at $x_0$, and the local  unstable leaf through $x_0$ meets $\mathcal L^{\s}$ transversely at $q$. Since the local leaves vary continuously in the $C^1$ topology, for $v$ close to $x_0$ there are unique local intersections
$$
\begin{aligned}
 y_v\in W^{\s}_{\loc}(v)\cap\mathcal L^{\u}
       &&\text{near }x_0,\qquad
 z_v\in W^{\u}_{\loc}(v)\cap\mathcal L^{\s}
       &&\text{near }q.
\end{aligned}
$$
They depend continuously on $v$. Since $\pi^{\u}(y_{x_0})=\pi^{\s}(z_{x_0})=q$ and $I(q)\in J$, we can choose a ball $B$ about $x_0$ sufficiently small so that $z_v \in \mathring{\mathcal L}^{\s}$ and $y_v\in \mathring{\mathcal L}^{\u}$  lies away from the orbit of $\Lambda$, and
\begin{equation}\label{eq:conn:3}
 I(\pi^{\u}(y_v))\in J,\qquad I(\pi^{\s}(z_v))\in J
 \qquad\text{for every }v\in B.
\end{equation}

Since $T$ preserves the Liouville measure $m$ and $m(B)>0$, Poincar\'e recurrence allows us to fix a recurrent point $x\in B$ and choose integers $j_i\to\infty$ such that $T^{j_i}(x)\to x$. Denote $y:=y_x$. Since $y\in W^{\s}(x)$, we also have $T^{j_i}(y)\to x$. For all sufficiently large $i$, $T^{j_i}(y)\in B$, and we define
$$
\begin{aligned}
 z_i:=z_{T^{j_i}(y)}
       \in W^{\u}_{\loc}\bigl(T^{j_i}(y)\bigr)\cap\mathcal L^{\s},\qquad
 w_i:=T^{-j_i}(z_i)\in W^{\u}(y).
\end{aligned}
$$

Set $q_-:=\pi^{\u}(y)$. By backward contraction, $w_i\to y$ in the intrinsic distance on $W^{\u}(y)$. Since $y$ lies in the interior of $W^{\u}_{\loc}(q_-)$, for all sufficiently large $i$ we have
$$
 z_i\in T^{j_i}(\mathcal L^{\u})\cap\mathcal L^{\s},\qquad
 w_i\in W^{\u}_{\loc}(q_-)\subset\mathcal L^{\u}.
$$
In particular, $\pi^{\u}(w_i)=q_-$. Since $y$ lies away from the orbit of $\Lambda$, so does $w_i$ for all sufficiently large $i$. This orbit is $T$-invariant, so the entire segment from $w_i$ to $z_i$ is disjoint from it.

Fix such an $i$ and set $q_+:=\pi^{\s}(z_i)$. The segment is a connection of length $j_i$. Setting  $v=x$ in the first inclusion  of  \eqref{eq:conn:3} and  $v=T^{j_i}(y)$ in the second, we obtain \eqref{eq:conn:2}.
\end{proof}

\subsection{Scattering map and frequency pairing}\label{sec:scattering}
Consider a connection with endpoints $w\in\mathcal L^{\u}$ and $z=T^j(w)\in\mathcal L^{\s}$. By invariance of $E_g^{\u}$, the tangent space to $T^j(\mathcal L^{\u})$ at $z$ contains $E_g^{\u}(z)$, which is complementary to $T_z\mathcal L^{\s}$. Thus the intersection is transverse and has dimension $2k$. Denote the local intersection through $z$ by $\Gamma$ and define
\begin{equation}\label{eq:fpair:1}
 \Theta_-=(\pi^{\u}\circ T^{-j})|_\Gamma,\qquad
 \Theta_+=\pi^{\s}|_\Gamma.
\end{equation}
Then $\Theta_\pm(z)=q_\pm$.

Let $v\in T_z\Gamma$. If $D\Theta_-(z)v=0$, then, since $\ker D\pi^{\u}(w)=E_g^{\u}(w)$, we have $DT^{-j}(z)v\in E_g^{\u}(w)$. By invariance of $E_g^{\u}$ and the inclusion $\Gamma\subset\mathcal L^{\s}$,
$$
 v\in E_g^{\u}(z)\cap T_z\mathcal L^{\s}=\{0\}.
$$
Similarly, if $D\Theta_+(z)v=0$, then $v\in E_g^{\s}(z)$, so
$$
 DT^{-j}(z)v\in E_g^{\s}(w)\cap T_w\mathcal L^{\u}=\{0\}.
$$
Hence $v=0$. Since $\dim\Gamma=\dim \Lambda$, after shrinking $\Gamma$, both maps are $C^1$ diffeomorphisms onto neighborhoods of their respective feet.

Note that the holonomy maps along the  stable or  unstable leaves of $T$ preserve the restriction of $\omega$ to transversals in the corresponding saturation, i.e.,
\begin{equation}\label{eq:fpair:2}
 \omega|_{\mathcal L^{\s/\u}}
 =(\pi^{\s/\u})^*(\omega|_{\Lambda}).
\end{equation}
See \cite[Lemma~9 and the proof of Theorem~8]{DelDelSea:08}. Applying this identity on $T^{-j}(\Gamma)$ and on $\Gamma$, and using the symplecticity of $T^j$, we obtain
\begin{equation}\label{eq:fpair:3}
 \Theta_-^*(\omega|_{\Lambda})=\Theta_+^*(\omega|_{\Lambda})=\omega|_\Gamma.
\end{equation}

Following~\citep{LiTur:26}, we define the \emph{scattering map}
\begin{equation}\label{eq:fpair:4}
 \Theta=\Theta_+\circ\Theta_-^{-1},\qquad \Theta(q_-)=q_+.
\end{equation}
This is a modification of the original scattering map in \citep{DelDelSea:08} in the sense that we have an additional finite-time transition $T^{-j}$ in $\Theta_-$. 
By construction, the map is a $C^1$ symplectic diffeomorphism from a neighborhood of $q_-$ onto a neighborhood of $q_+$. This conclusion holds even if either foot is a critical point of the action map $I$. For $\Lambda=\mathbb D$, Lemma~\ref{lem:extension} gives $C^{\ell-2}$ regularity for $\Gamma$, $\Theta_\pm$ and $\Theta$.

Let $\Theta$ be the scattering map associated with a connection whose feet $q_-,q_+$ satisfy $I(q_\pm)\in\mathcal I$, and let $\rho$ be the frequency map in \eqref{eq:conn:1}. We say that the connection \emph{admits a frequency pairing map} if the map
\begin{equation}\label{eq:fpair:5}
 \mathcal{R}(v)=\bigl(\rho(I(v)),\,\rho(I(\Theta(v)))\bigr)
\end{equation}
is a local diffeomorphism at $q_-$.

When $\mathcal{R}$ is locally invertible, the arrival frequency gives local coordinates on the departure torus near $q_-$. Likewise, the departure frequency gives local coordinates on the arrival torus near $q_+$. This is the key consequence used later in Lemma~\ref{lem:torusval}.

\begin{lem}
\label{lem:freqpair}
Fix a connection of length $j$ with feet $q_-,q_+$ such that $I(q_\pm)\in\mathcal I$, and denote its endpoints by $w$ and $z=T^j(w)$. For every integer $r'\geq 1$, there exists $h \in \phs^\infty_\omega(M)$ arbitrarily $C^{r'}$-close to $g$ such that $T_h:=h^{n_p}$ coincides with $T$ near $\Lambda$ and has the same connection with the same feet $q_-,q_+$, that is,
$$
 w\in W^{\u}_{\loc}(q_-;h),\qquad
 z\in W^{\s}_{\loc}(q_+;h),\qquad
 T_h^i(w)=T^i(w)\qquad (0\leq i\leq j).
$$
Moreover, under $h$ the same connection admits a frequency pairing map $\mathcal{R}_h$.
\end{lem}

Note that $T_h$ coincides with $T$ near $\Lambda$. So,  they have the same  frequency map $\rho$   in \eqref{eq:conn:1} and hence $\mathcal{R}_h$ is given by \eqref{eq:fpair:5} with $\Theta_h$ in place of $\Theta$.

\begin{proof}
Let $\mathcal T_\pm$ be the tori of constant action through $q_\pm$. Using the projections in \eqref{eq:ext:2}, we define
$$
L_-:=T^j\bigl((\pi^{\u})^{-1}(\mathcal T_-)\bigr),
\qquad
L_+:=(\pi^{\s})^{-1}(\mathcal T_+).
$$
Since $\mathcal T_\pm$ are Lagrangian in $\Lambda$ and $T^j$ is symplectic,  equation \eqref{eq:fpair:2} gives $\omega|_{L_\pm}=0$. Since 
$\dim L_\pm = k+\dim E_g^{\s}=\tfrac12\dim M$,  both $L_\pm$ are Lagrangian.

By Definition~\ref{def:connection}, the point $z$ lies outside the orbit of $\Lambda$ and $g^n(z)$ approaches that orbit as $n\to\pm\infty$. Choose a Darboux ball $B$ centered at $z$ whose closure does not intersect the orbit of $\Lambda$ and every $g^n(z)$ with $n\ne 0$.

Note that, for each fixed Lagrangian plane, the Lagrangian planes transverse to it form an open dense set. Thus $T_z L_-$ and $T_z L_+$ have a common Lagrangian complement (note that $L_\pm$ both contain $z$ by definition). Consequently, we can choose Darboux coordinates $(x,y)$ centered at $z$ such that
$$
T_zL_-=\{y=0\},\qquad T_zL_+=\{y=Sx\}
$$
for a symmetric matrix $S$. Let $\chi$ be a  $C^\infty$ cut-off function equal to $1$ near $z$ and compactly supported in $B$. The Hamiltonian
$
F_\varepsilon(x,y)=\tfrac{\varepsilon}{2}\chi(x,y)|x|^2
$
has time-one map $\Phi_\varepsilon(x,y)=(x,y+\varepsilon x)$ near $z$. Hence
\begin{equation}\label{eq:fpair:6}
T_z\Phi_\varepsilon(L_-)\cap T_z L_+=\{y=\varepsilon x\}\cap T_z L_+=\{0\},
\end{equation}
 whenever $\varepsilon$ is not an eigenvalue of $S$.
Since $\Phi_\varepsilon\to\operatorname{Id}$ in $C^{\infty}$ as $\varepsilon\to 0$, given any neighborhood  $\mathcal{U}$ of $g$, we can take $\eps$ such that
$
h:=\Phi_\eps\circ g\in\phs^\infty_\omega(M)\cap\mathcal{U}$
and \eqref{eq:fpair:6} holds.

 By the choice of $B$ and since $\Phi_\varepsilon(z)=z$, we have $T_h=T$ near $\Lambda$ and the original connection is preserved. The local unstable leaves and their projections near $w$, as well as the local stable leaves and their projections near $z$, agree for $g$ and $h$. Moreover, $T_h^j=\Phi_\varepsilon\circ T^j$ near $w$.

Finally, we show that $\mathcal{R}_h$ is a local diffeomorphism near $q_-$.
For sufficiently small neighborhoods $U$ of $w$ and $V$ of $z$, denote
$$
\Gamma_h:=\Phi_\varepsilon\bigl(T^j(\mathcal L^{\u}\cap U)\bigr)
              \cap\mathcal L^{\s}\cap V.
$$
By \eqref{eq:fpair:1}, the two local diffeomorphisms
$$
\Theta_{-,h}=(\pi^{\u}\circ T^{-j}\circ\Phi_\varepsilon^{-1})|_{\Gamma_h},
\qquad
\Theta_{+,h}=\pi^{\s}|_{\Gamma_h}
$$
satisfy
$$
\Theta_{-,h}^{-1}(\mathcal T_-)=\Gamma_h\cap\Phi_\varepsilon(L_-),
\qquad
\Theta_{+,h}^{-1}(\mathcal T_+)=\Gamma_h\cap L_+.
$$

Let $\xi\in\ker D\mathcal{R}_h(q_-)$. Since $D\rho(I(q_\pm))$ is invertible by \eqref{eq:conn:1} and $\ker DI(q_\pm)=T_{q_\pm}\mathcal T_\pm$, formula~\eqref{eq:fpair:5} gives
$$
 \xi\in T_{q_-}\mathcal T_-,
 \qquad
 D\Theta_h(q_-)\xi\in T_{q_+}\mathcal T_+.
$$
By \eqref{eq:fpair:4}, $\Theta_h=\Theta_{+,h}\circ\Theta_{-,h}^{-1}$. Thus the two vectors pull back to the same vector in $T_z\Gamma_h$,
$$
 \eta:=D(\Theta_{-,h}^{-1})(q_-)\xi
      =D(\Theta_{+,h}^{-1})(q_+)\,D\Theta_h(q_-)\xi.
$$

On the one hand, since $\xi$ is tangent to $\mathcal T_-$, the first expression for $\eta$ gives
$$
 \eta\in T_z\bigl(\Theta_{-,h}^{-1}(\mathcal T_-)\bigr)
      = T_z\bigl(\Gamma_h\cap\Phi_\varepsilon(L_-)\bigr)
      \subset T_z\Phi_\varepsilon(L_-).
$$
On the other hand, since $D\Theta_h(q_-)\xi$ is tangent to $\mathcal T_+$, the second expression gives
$$
 \eta\in T_z\bigl(\Theta_{+,h}^{-1}(\mathcal T_+)\bigr)
      = T_z(\Gamma_h\cap L_+)
      \subset T_zL_+.
$$
By \eqref{eq:fpair:6}, $\eta=0$ and hence $\xi=D\Theta_{-,h}(z)\eta=0$. Since the domain and codomain of $\mathcal{R}_h$ are both $2k$-dimensional, $\mathcal{R}_h$ is a local diffeomorphism at $q_-$.
\end{proof}

In Appendix~\ref{app:connections} we extend Lemma~\ref{lem:freqpair} to connections with feet in possibly different images of $\Lambda$ under $g$.

\subsection{KAM tori and persistence of the frequency pairing}\label{sec:persistence}
Let $g,p,T_g,\mathbb D$ be as in Lemma~\ref{lem:extension}. As $g$ is fixed now, we simply write $T:=T_g$.
Fix $\tau>k+1$ and apply Lemma~\ref{lem:extension} with an integer
$\ell\geq 4$ to be specified in Lemma~\ref{lem:kam-pair}. After shrinking
$\mathbb D$, the resulting extension $\widehat T$ agrees with $T$ on a
neighborhood $U$ of $\mathbb D$.

Since $I(z)\in[0,\delta]^k$ implies $|z|^2=2\sum_{j=1}^k I_j(z)\leq 2k\delta$, we may choose $\delta>0$ such that
$I^{-1}([0,\delta]^k)\subset\operatorname{int}\mathbb D$.
By Lemma~\ref{lem:radial}, $D\rho(0)=D^2P(0)$ is invertible. By continuity of $D\rho$ at 0, we have for sufficiently small $\delta$ that
\begin{equation}\label{eq:kam:1}
 \|D\rho(I)-D\rho(0)\|<\frac{1}{4\bigl\|(D^2P(0))^{-1}\bigr\|},\qquad I\in [0,\delta]^k.
\end{equation}
Fix an open box
$\mathcal I\Subset(0,\delta)^k$. Since $I_j=|z_j|^2/2$, every value in
$\mathcal I$ is a regular value of $I$.

Assume that $T$ has a homoclinic connection to $\mathbb{D}$ with feet $q_-,q_+$ satisfying
$I(q_-),I(q_+)\in\mathcal I$ and endpoints $w$ and $z=T^j(w)$, and assume that this connection  admits a frequency pairing map $\mathcal{R}$.
We consider   local stable and unstable leaves that are sufficiently short so that the saturations $\mathcal{L}^{\s/\u}$ lie in $U$ (see \eqref{eq:ext:2}).
 Up to replacing $w$ by $T^{-n_\c}(w)$ and $z$ by $T^{n_\c}(z)$ for sufficiently large
integer $n_\c$, we may assume that $w,z\in U$.  With the endpoints relabeled, we have
\begin{equation}\label{eq:kam:2}
z=T^N(w),\qquad N=2n_\c+j.
\end{equation}
 Since $T|_{\mathbb D}$
preserves the actions, the frequency pairing of the new connection is $\mathcal{R}\circ T|_{\mathbb D}^{n_\c}$. Let us still denote it by $\mathcal{R}$ and denote the feet by $q_-,q_+$.

Choose a neighborhood $V_0$ of $q_-$ on which $\mathcal{R}$ is a diffeomorphism
onto its image. Fix open frequency boxes $\Omega^-$ around $\rho(I(q_-))$
and $\Omega^+$ around $\rho(I(q_+))$ such that
\begin{equation}\label{eq:kam:3}
 \overline{\Omega^-}\times\overline{\Omega^+}
 \subset \mathcal{R}(V_0).
\end{equation}

Now consider a symplectic diffeomorphism $h$ sufficiently $C^r$-close to $g$, with $r\geq\ell$, and write $T_h=h^{n_p}$. Fix an extension $\widehat T_h$ as in
Corollary~\ref{cor:hatT}, with associated disk $\mathbb D_h$, local stable and unstable
saturations $\mathcal L_h^{\s/\u}$, and projections $\pi_h^{\s/\u}$ onto $\mathbb D_h$.

Since $T^N(\mathcal L^{\u})$ and $\mathcal L^{\s}$ meet transversely at the arrival
endpoint $z=T^N(w)$ of~\eqref{eq:kam:2}, $T_h^N(\mathcal L_h^{\u})$ and
$\mathcal L_h^{\s}$ meet transversely near $z$. The restrictions of
$\pi_h^{\u}\circ T_h^{-N}$ and $\pi_h^{\s}$ to this local intersection are $C^1$-close to the maps in~\eqref{eq:fpair:1}, and hence are local
diffeomorphisms. For $z'$ in this local intersection near $z$, the scattering map $\Theta_h$ is given by
\begin{equation}\label{eq:kam:4}
w'=T_h^{-N}(z'),\qquad v=\pi_h^{\u}(w'),\qquad
\Theta_h(v)=\pi_h^{\s}(z').
\end{equation}
The departure endpoint $w'$ is near $w$. 

Fix an open set $\Omega\Subset\rho(\mathcal I)$ containing
$\overline{\Omega^-}\cup\overline{\Omega^+}$. For $c>0$, let $\dc(c,\tau)$ denote the
set of \emph{$(c,\tau)$-Diophantine} frequencies, that is, the vectors $\nu\in\R^k$ satisfying
\begin{equation}\label{eq:kam:5}
|b\cdot\nu-\ell|\geq c\,|b|_\infty^{-\tau}
\qquad\text{for every }b\in\Z^k\setminus\{0\}
\text{ and }\ell\in\Z,
\end{equation}
where $|b|_\infty=\max_{1\leq i\leq k}|b_i|$. Put
\begin{equation}\label{eq:kam:6}
\Omega_{c,\tau}:=\Omega\cap\dc(c,\tau).
\end{equation}
Let $\operatorname{pr}_1\colon\Omega\times\T^k\to\Omega$ be the projection onto the
first coordinate, given by $\operatorname{pr}_1(\nu,\pp)=\nu$.

\begin{lem}\label{lem:kam-pair}
For each $\tau>k+1$, there exist integers $\ell=\ell(\tau)\geq 4$ and $r=r(k,\tau)\geq\ell$ with the following property. Suppose that $T$ has a homoclinic connection to $\mathbb D$ admitting a frequency pairing map $\mathcal R$, and fix the boxes $\Omega^\pm$ as in~\eqref{eq:kam:3}. Then for every sufficiently small $c>0$, there exists a $C^r$-neighborhood $\mathcal U_c$ of $g$ in $\symp^r(M)$ such that the following hold for every $h\in\mathcal U_c$.
\begin{enumerate}[label=\textup{(\roman*)},nosep]
\item We can choose $C^1$ diffeomorphisms $K_h$ such that	
\begin{equation}\label{eq:kam:7}
\begin{gathered}
 K_h\colon\Omega\times\T^k\longrightarrow \mathbb D_h^{K}\subset\mathbb D_h,\\
 K_h\to K_g\quad\text{in }C^1(\Omega\times\T^k),\qquad K_g(\nu,\pp)=(\rho^{-1}(\nu),\pp).
\end{gathered}
\end{equation}
Here we identify $\mathbb D_h$ with $\mathbb D$ by the graph projection of Corollary~\ref{cor:hatT}. The convergence holds for fixed $c$ as $h\to g$ in $C^r$.
For each $\nu\in\Omega_{c,\tau}$, the map $K_h(\nu,\cdot)$ parametrizes a $T_h$-invariant $k$-torus and satisfies
\begin{equation}\label{eq:kam:8}
T_h\bigl(K_h(\nu,\pp)\bigr)=K_h(\nu,\pp+\nu),\qquad
\pp\in\T^k.
\end{equation}

\item Write $\rho_h=\operatorname{pr}_1\circ K_h^{-1}$ on $\mathbb D_h^{K}$. There is an open set $V_h^-\subset \mathbb D_h^{K}$ with
$\Theta_h(V_h^-)\subset \mathbb D_h^{K}$ such that the frequency pairing
\begin{equation}\label{eq:kam:9}
\mathcal{R}_h\colon V_h^-\longrightarrow\Omega^-\times\Omega^+,\qquad
\mathcal{R}_h(v)=\bigl(\rho_h(v),\,\rho_h(\Theta_h(v))\bigr)
\end{equation}
is a $C^1$ diffeomorphism onto $\Omega^-\times\Omega^+$, and $\mathcal{R}_h\to \mathcal{R}$ in $C^1$.
\end{enumerate}
\end{lem}

\begin{proof}
Item (i) is the classical result on the differentiable parametrization of KAM tori by their frequencies (see, e.g., \cite{Laz:73,Sva:80,Pos:82}), so we put its proof in the appendix. More specifically, we use Shang's theorem~\cite[Theorem~1.1]{Sha:00}, which adapts P\"oschel's theory for Hamiltonian systems to finitely differentiable exact symplectic maps.  It gives a torus for each prescribed Diophantine frequency and Whitney estimates for both the frequency map and the parametrization of the tori.  We verify the conditions of this theorem and deduce~\eqref{eq:kam:7} and~\eqref{eq:kam:8} in Appendix~\ref{app:kam}.

In what follows, we prove the statements in item (ii).
By~\eqref{eq:kam:3} and the choice of $\Omega$, we can choose a compact domain $L\subset V_0$ such that
$$
 \overline{\Omega^-}\times\overline{\Omega^+}
\subset \mathcal{R}(\operatorname{int} L) \subset \mathcal{R}(L) \subset \Omega\times\Omega.
$$

Since $\mathcal{R}(L)\subset\Omega\times\Omega$, formulas~\eqref{eq:fpair:5} and~\eqref{eq:kam:7} give $L\cup\Theta(L)\subset\mathbb D_g^K$. We obtain on a neighborhood of $L\cup\Theta(L)$ that
$$
 \rho_h=\operatorname{pr}_1\circ K_h^{-1}
 \xrightarrow{C^1}
 \operatorname{pr}_1\circ K_g^{-1}=\rho\circ I.
$$
	By Corollary~\ref{cor:hatT} and transversality, the restrictions of $\pi_h^{\u}\circ T_h^{-N}$ and $\pi_h^{\s}$ to the local intersection of $T_h^N(\mathcal L_h^{\u})$ and $\mathcal L_h^{\s}$ converge in $C^1$ to $\Theta_-$ and $\Theta_+$ in~\eqref{eq:fpair:1}, respectively, for the connection~\eqref{eq:kam:2}. 
The $C^1$ convergence of $\rho_h$ and $\Theta_h$ then gives $\mathcal{R}_h\to \mathcal{R}$ in $C^1$ on $L$ by~\eqref{eq:fpair:5} and~\eqref{eq:kam:9}.

By the choice of $V_0$ before~\eqref{eq:kam:3}, $\mathcal{R}$ is a diffeomorphism on $V_0$. It then follows from the compactness of $L$ that the inclusion
$
 \overline{\Omega^-}\times\overline{\Omega^+}\subset \mathcal{R}(\operatorname{int}L)
$
persists with $\mathcal{R}_h$ in place of $\mathcal{R}$, and $\mathcal{R}_h$ maps the open set
$$
 V_h^-:=(\mathcal{R}_h|_{\operatorname{int}L})^{-1}(\Omega^-\times\Omega^+)
$$
diffeomorphically onto $\Omega^-\times\Omega^+$.
\end{proof}

\begin{rem}\label{rem:ell}
The dependence of $\ell$ on the Diophantine exponent $\tau$ comes from the KAM argument in the proof of Lemma~\ref{lem:kam-pair}\textup{(i)}. The choice of $\ell(\tau)$ therein is nondecreasing in $\tau$. For all other applications of Corollary~\ref{cor:hatT} in this paper, it suffices to take $\ell=4$.
\end{rem}

\par\Needspace{5\baselineskip}
\section{Ambient density  on KAM tori}\label{sec:density}

Let $\mathcal U_c$ be as in Lemma~\ref{lem:kam-pair} for $c>0$ sufficiently small. Throughout this section, we write $h$ for an arbitrary map in $\mathcal U_c$, and let $K_h,\mathbb{D}_h,V_h^-$ be as in the lemma.
We call the frequencies $\nu\in\Omega_{c,\tau}$ and the corresponding tori $K_h(\nu,\T^k)$ \emph{admissible}.

For a measurable set $A\subset M$, denote by $\hat A$ the set of its Lebesgue density points in $M$, that is,
\begin{equation}\label{eq:ind:1}
 \hat A:=\left\{x\in M:\lim_{r\downarrow0}\frac{m(A\cap B(x,r))}{m(B(x,r))}=1\right\},
\end{equation}
where $B(x,r)$ denotes a ball of radius $r$ centered at $x$.  Note that $\hat A$ is Borel and, if $A$ is $h$-invariant, then so is $\hat A$.

Let $\mathcal F^{\s}$ and $\mathcal F^{\u}$ denote the stable and unstable foliations of $h$, respectively. We follow the terminology of~\citep{AviBocWil:09,BurWil:10}.

\begin{defi}[Bi-essential saturation]\label{def:bisat}
A measurable set $A\subset M$ is called \emph{bi-essentially saturated} if, for each $\sigma\in\{\s,\u\}$, there exists a measurable set $A^\sigma\subset M$ satisfying
\begin{equation}\label{eq:ind:2}
 m(A^\sigma\triangle A)=0\qquad \text{and}\qquad
 x\in A^\sigma\implies W^\sigma(x)\subset A^\sigma.
\end{equation}
Such a set $A^\sigma$ is called an \emph{essential $\mathcal F^\sigma$-saturate} of $A$.
\end{defi}

By the discussion following Corollary~2.11 of \citep{BurPugShuWil:01}, we can choose $A^\sigma$ to be Borel.

Take the local unstable leaves in $\mathcal L_h^{\u}$ short enough that~\eqref{eq:hatT:1} holds over the admissible tori. Let $\Sigma$ be a sufficiently small $C^2$ disk open in $\mathcal L_h^{\u}$, transverse to $\mathcal{F}^{\s}$ and such that $\pi_h^{\u}(\Sigma)\subset V_h^-$. Denote by $m_{\Sigma}$ the induced volume on $\Sigma$ and let
\begin{equation}\label{eq:ind:2a}
 \Sigma_{c,\tau}:=\{q\in\Sigma:(\rho_h\circ\pi_h^{\u})(q)\in\Omega_{c,\tau}\}.
\end{equation}

\begin{prop}\label{prop:indicator}
For every bi-essentially saturated measurable set $A$, there exists a constant $i(A)\in\{0,1\}$ such that, for every such transversal $\Sigma$,
\begin{equation}\label{eq:ind:4}
 \mathbf1_{A^{\s}}(q)=\mathbf1_{\hat A}(q)=i(A)
 \qquad\text{for }m_{\Sigma}\text{-almost every }q\in\Sigma_{c,\tau}.
\end{equation}
\end{prop}

The remainder of this section is devoted to the proof of this proposition.

\subsection{Density points on departure tori}

Recall $T_h$ defined in Corollary~\ref{cor:hatT}. Following~\cite{AviBocWil:09}, we denote by $CB^+$ and $CB^-$ the sets of forward and backward center-bunched points of $T_h$, respectively.  A point $x$ belongs to $CB^+$ if there exist $\eps>0$ and integers $0=n_0<n_1<\cdots$ with $n_{i+1}/n_i\to1$ such that for every $i \geq 0$, writing $z=T_h^{n_i}(x)$, $j=n_{i+1}-n_i$ and $L=D(T_h^j)_z|_{E_h^{\c}(z)}$, one has
\begin{equation}\label{eq:cbtori:1}
 \|D(T_h^j)_z|_{E_h^{\s}(z)}\|\,\|L\|\,\|L^{-1}\|\leq e^{-\eps j}.
\end{equation}
A point belongs to $CB^-$ if it belongs to $CB^+$  for $T_h^{-1}$ and $E_h^{\u}$.

The following lemma follows immediately from Proposition~2.2 and Theorem~B of~\cite{AviBocWil:09} applied to $T_h$, which has the same stable and unstable leaves as $h$.

\begin{lem}\label{lem:leafden}
For every bi-essentially saturated measurable set $A$, the characteristic function $\mathbf1_{\hat A}$ satisfies
$$
\begin{aligned}
 x\in CB^+,\ y\in W^{\s}(x)&\implies \mathbf1_{\hat A}(y)=\mathbf1_{\hat A}(x),\\
 x\in CB^-,\ y\in W^{\u}(x)&\implies \mathbf1_{\hat A}(y)=\mathbf1_{\hat A}(x).
\end{aligned}
$$
\end{lem}

\begin{lem}\label{lem:cbtori}
Every admissible torus given by $K_h(\nu,\T^k)$  with  $\nu\in\Omega_{c,\tau}$
is contained in $CB^+\cap CB^-$.
\end{lem}
\begin{proof}
By Corollary~\ref{cor:hatT} and continuity of the partially hyperbolic splitting, after shrinking $\mathcal U_c$, the estimates in~\eqref{eq:ext:1} hold for $T_h$ on $\mathbb{D}_h$, with slightly increased $\lambda,\mu$ still satisfying $\lambda\mu^2<1$.
Since every admissible torus is contained in  $\mathbb{D}_h$ and  $T_h$-invariant by~\eqref{eq:kam:8}, iterating these estimates gives the upper bound $C(\lambda\mu^2)^j$ for the left-hand side of~\eqref{eq:cbtori:1}, where $C>0$ is independent of $j$. We then choose $\eps>0$ and an integer $j\geq 1$ such that
$
 C(\lambda\mu^2)^j<e^{-\eps j}.
$
Taking $n_i=ij$, we see that every admissible torus is contained in $CB^+$. The proof for $CB^-$ is similar.
\end{proof}

Fix a bi-essentially saturated measurable set $A$.
Suppose that $v$ and $\Theta_h(v)$ both lie on admissible tori. Write $w$ and $z=T_h^N(w)$ for the departure and arrival points of the orbit segment defining this transition. By~\eqref{eq:kam:4} and~\eqref{eq:hatT:1}, we have
$$
w\in W^{\u}_{\loc}(v;h),\qquad
z=T_h^N(w)\in W^{\s}_{\loc}(\Theta_h(v);h).
$$
By invariance of the stable and unstable foliations, for every $j\geq 0$,
$$
 T_h^{j+N}(w)=T_h^j(z)\in W^{\u}(T_h^{j+N}(v);h)\cap W^{\s}(T_h^j(\Theta_h(v));h).
$$
Since $T_h^{j+N}(v)$ and $T_h^j(\Theta_h(v))$ lie on admissible tori, Lemmas~\ref{lem:leafden} and~\ref{lem:cbtori} give
\begin{equation}\label{eq:tval:1}
 \mathbf1_{\hat A}(T_h^{j+N}(v))=\mathbf1_{\hat A}(T_h^j(z))=\mathbf1_{\hat A}(T_h^j(\Theta_h(v))).
\end{equation}

Denote
\begin{equation}\label{eq:tval:1a}
 \Omega^\pm_{c,\tau}:=\Omega^\pm\cap\Omega_{c,\tau},
\end{equation}
where $\Omega^\pm$ are the open frequency boxes   around $\rho(I(q_\pm))$ chosen before~\eqref{eq:kam:3}. 

To see that both sets have positive measure, we recall the following estimate.
Let $P\subset\mathbb R^k$ be a bounded frequency box and $\beta>k$. Covering $P$ by finitely many unit cubes and applying  \cite[Lemma~3.9]{Lla:01} gives, for all sufficiently small $c>0$,
\begin{equation}\label{eq:gen:2}
 |P\setminus\dc(c,\beta)|\leq C(P,k,\beta)c ,
\end{equation}
where $\dc(c,\beta)$ is defined in \eqref{eq:kam:5} and $|\cdot|$ denotes $k$-dimensional Lebesgue measure.
Since $\tau>k$, applying~\eqref{eq:gen:2} with $P=\Omega^\pm$ and $\beta=\tau$ gives $|\Omega^\pm_{c,\tau}|>0$ for all sufficiently small $c>0$.

  Let $d\pp$ denote the normalized Lebesgue measure on $\mathbb T^k$. For  each $\rho\in \Omega^-_{c,\tau}\cup \Omega^+_{c,\tau}$, set
\begin{equation}\label{eq:tval:2}
 e(\rho):=\int_{\mathbb T^k} \mathbf1_{\hat A}(K_h(\rho,\pp))\,d\pp .
\end{equation}

\begin{lem}\label{lem:torusval}
For each bi-essentially saturated measurable set $A$ there exists $i(A)\in\{0,1\}$ such that
$$
 \mathbf1_{\hat A}(K_h(\rho,\pp))=i(A)
 \qquad\text{for Lebesgue-almost every }(\rho,\pp)\in \Omega^-_{c,\tau}\times\mathbb T^k.
$$
\end{lem}

\begin{proof}
Since $\hat A$ is Borel and $K_h$ is continuous by~\eqref{eq:kam:7}, the function $(\rho,\pp)\mapsto\mathbf1_{\hat A}(K_h(\rho,\pp))$ is jointly  measurable. Hence $e$ is also  measurable by~\eqref{eq:tval:2}.

For each $\rho\in\Omega^-_{c,\tau}\cup\Omega^+_{c,\tau}$, translation by $\rho$ on $\T^k$ is ergodic. Thus, for every continuous function $\psi\in C(\T^k)$, Birkhoff's ergodic theorem gives, for Lebesgue-almost every $\pp_0\in\T^k$,
\begin{equation}\label{eq:tval:3}
\begin{aligned}
 &\lim_{n\to\infty}\frac1n\sum_{j=0}^{n-1}
 \bigl|\mathbf1_{\hat A}(K_h(\rho,\pp_0+j\rho))-\psi(\pp_0+j\rho)\bigr|
=\int_{\T^k}\bigl|\mathbf1_{\hat A}(K_h(\rho,\pp))-\psi(\pp)\bigr|\,d\pp .
\end{aligned}
\end{equation}
Since $C(\T^k)$ is separable, the above equality holds on a common  full measure set of $\pp_0$  for all $\psi\in C(\T^k)$. 
Let $E^\pm$ be the set of pairs $(\rho,\pp_0)\in\Omega^\pm_{c,\tau}\times\T^k$ for which~\eqref{eq:tval:3} fails for some $\psi\in C(\T^k)$. It suffices to consider $\psi$ in a countable dense subset of $C(\T^k)$, so $E^\pm$ is measurable. We thus have $ |E^\pm|=0$ by Fubini's theorem.

By~\eqref{eq:kam:4}, \eqref{eq:kam:7} and~\eqref{eq:kam:9}, the maps
$$
 K_h^{-1}\circ \mathcal{R}_h^{-1},\qquad K_h^{-1}\circ\Theta_h\circ \mathcal{R}_h^{-1}
$$
are $C^1$ local diffeomorphisms on $\Omega^-\times\Omega^+$. Hence, we can cover $\Omega^-\times\Omega^+$ by countably many open sets on each of which both maps are diffeomorphisms onto their images. This shows that the preimage  of $E^-$ by the first map and that of $E^+$ by the second both have measure zero. As a result,
for Lebesgue-almost every $(\rho,\rho')\in\Omega^-_{c,\tau}\times\Omega^+_{c,\tau}$, writing $v=\mathcal{R}_h^{-1}(\rho,\rho')$, we have
\begin{equation}\label{eq:tval:4}
 K_h^{-1}(v)=(\rho,\pp_0)\notin E^-,\qquad
 K_h^{-1}(\Theta_h(v))=(\rho',\pp'_0)\notin E^+.
\end{equation}
Moreover, for Lebesgue-almost every such pair $(\rho,\rho')$, translation by $(\rho,\rho')$ on $\T^{2k}$ is uniquely ergodic.

Fix such a pair satisfying~\eqref{eq:tval:4}. By~\eqref{eq:kam:9}, $v$ and $\Theta_h(v)$ lie on the admissible tori of frequencies $\rho$ and $\rho'$, respectively. By~\eqref{eq:kam:8},~\eqref{eq:tval:4} and~\eqref{eq:tval:1}, we have for every $j\geq 0$ that
$$
\begin{aligned}
 \mathbf1_{\hat A}(K_h(\rho,\pp_0+(j+N)\rho))
 =\mathbf1_{\hat A}(K_h(\rho',\pp'_0+j\rho')).
\end{aligned}
$$
 Thus, for any $\psi_-,\psi_+\in C(\T^k)$, we can write
\begin{equation}\label{eq:pptri}
 \begin{aligned}
 &|\psi_-(\pp_0+(j+N)\rho)-\psi_+(\pp'_0+j\rho')|\\
 &\quad\leq |\psi_-(\pp_0+(j+N)\rho)-\mathbf1_{\hat A}(K_h(\rho,\pp_0+(j+N)\rho))|\\
 &\qquad+|\mathbf1_{\hat A}(K_h(\rho',\pp'_0+j\rho'))-\psi_+(\pp'_0+j\rho')|.
\end{aligned}
\end{equation}

Now consider the orbit of $(\pp_0+N\rho,\pp'_0)$ under translation by $(\rho,\rho')$ on $\T^{2k}$.  By unique ergodicity of this translation,~\eqref{eq:pptri} and~\eqref{eq:tval:3}, we obtain
$$
\begin{aligned}
 &\int_{\T^{2k}}|\psi_-(\pp)-\psi_+(\pp')|\,d\pp\,d\pp'\\
 &\quad=\lim_{n\to\infty}\frac1n\sum_{j=0}^{n-1}
 |\psi_-(\pp_0+(j+N)\rho)-\psi_+(\pp'_0+j\rho')|\\
 &\quad\leq \int_{\T^k}|\mathbf1_{\hat A}(K_h(\rho,\pp))-\psi_-(\pp)|\,d\pp
+\int_{\T^k}|\mathbf1_{\hat A}(K_h(\rho',\pp'))-\psi_+(\pp')|\,d\pp'.
\end{aligned}
$$
where shifting the first time average by $N$ does not affect its limit.

By density of continuous functions in $L^1(\T^k)$, the above inequality between the integrals holds for any $\psi_-,\psi_+\in L^1(\T^k)$. Taking $\psi_-=\mathbf1_{\hat A}(K_h(\rho,\cdot))$ and $\psi_+=\mathbf1_{\hat A}(K_h(\rho',\cdot))$, we obtain
$$
 \mathbf1_{\hat A}(K_h(\rho,\pp))=\mathbf1_{\hat A}(K_h(\rho',\pp'))
 \qquad\text{for Lebesgue-almost every }(\pp,\pp')\in\T^{2k}.
$$
Integrating both sides with respect to $\pp'$ and using~\eqref{eq:tval:2}, we obtain
$$
 \mathbf1_{\hat A}(K_h(\rho,\pp))=e(\rho')\in\{0,1\}
 \qquad\text{for Lebesgue-almost every }\pp\in\T^k.
$$
Note that the above equality holds for Lebesgue-almost every $(\rho,\rho')\in\Omega^-_{c,\tau}\times\Omega^+_{c,\tau}$.
Since $|\Omega^+_{c,\tau}|>0$, Fubini's theorem gives some $\rho'_0\in\Omega^+_{c,\tau}$ such that
$$
 \mathbf1_{\hat A}(K_h(\rho,\pp))=e(\rho'_0)\in\{0,1\}
$$
for Lebesgue-almost every $(\rho,\pp)\in\Omega^-_{c,\tau}\times\T^k$. Taking $i(A):=e(\rho'_0)$ completes the proof.
\end{proof}

\subsection{Ambient density on transversals}\label{sec:densitytrans}

We prove two lemmas that hold for every $C^2$ partially hyperbolic diffeomorphism $h$ preserving $m$.
Write $d=\dim M$ and $d_\sigma=\dim E^\sigma$ for $\sigma\in\{\s,\u\}$.
\begin{defi}[Foliation box and transversal]\label{def:stable-box}
Let $\sigma\in\{\s,\u\}$, and let $B^j$ be the open unit ball in $\mathbb R^j$. A {\em foliation box} for $\mathcal F^\sigma$ is an open set $U\subset M$ with a homeomorphism $\Psi:B^{d-d_\sigma}\times B^{d_\sigma}\to U$ whose slices $\Psi(\{\zeta\}\times B^{d_\sigma})$ are local leaves of $\mathcal F^\sigma$. A complementary {\em transversal} is a $C^2$-embedded  $(d-d_\sigma)$-dimensional disk $\Sigma\subset U$ meeting each such slice exactly once, with $T_xM=T_x\Sigma\oplus E^\sigma(x)$ at every $x\in\Sigma$.
\end{defi}

Since $A^\sigma$ is Borel, the set
\begin{equation}\label{eq:tvol:1}
 A^\sigma_\Sigma:=A^\sigma\cap\Sigma
\end{equation}
is Borel in $\Sigma$. For $x\in \Sigma$, we denote by $B_\Sigma(x,r)$ the ball in $\Sigma$ centered at $x$ of radius $r$.  

\begin{lem}\label{lem:transvol}
Fix $\sigma\in\{\s,\u\}$, two foliation boxes $U_0\Subset U$ for $\mathcal F^\sigma$ and a transversal $\Sigma\subset U$ as in Definition~\ref{def:stable-box}. There exist constants $0<C_0\leq C_1$ and $r_0>0$ such that, for every bi-essentially saturated measurable set $A\subset M$, every $x\in\Sigma\cap U_0$ and every $0<r<r_0$, we have
\begin{equation}\label{eq:tvol:2}
 C_0\,r^{d_{\sigma}}m_\Sigma(A^{\sigma}_\Sigma\cap B_\Sigma(x,C_0r))
 \leq m(A\cap B(x,r))
 \leq C_1\,r^{d_{\sigma}}m_\Sigma(A^{\sigma}_\Sigma\cap B_\Sigma(x,C_1r)).
\end{equation}
\end{lem}
\begin{proof}
Fix any $x\in \Sigma$. We prove the lemma for points close to $x$, and the uniform estimates follow immediately from the compactness of $\Sigma\cap \overline{U}_0$.
 Choose local $C^2$ coordinates $(\xi,\eta)\in\R^{d-d_{\sigma}}\times\R^{d_{\sigma}}$ in a small neighborhood of $x$ such that  $\Sigma=\{\eta=0\}$ and the slices $\Sigma_\eta$ of constant $\eta$-coordinate are uniformly transverse to $E^{\sigma}$. Write $\pi_\eta^{\sigma}:\Sigma\to\Sigma_\eta$ for the local holonomy along $\mathcal{F}^\sigma$. For every small $t$ and $|\eta|<t$, the saturation property in~\eqref{eq:ind:2} gives
\begin{equation}\label{eq:tvol:3}
 A^{\sigma}\cap\pi_\eta^{\sigma}(B_\Sigma(x,t))
 =\pi_\eta^{\sigma}\bigl(A^{\sigma}_\Sigma\cap B_\Sigma(x,t)\bigr).
\end{equation}
On the one hand, the holonomy estimate in~\cite[Equation (5.1)]{AviBocWil:09} extends to $C^2$ transversals by $C^1$ approximation. Applying it to $\pi_\eta^\sigma$, we see that the $m_{\Sigma_\eta}$-volume of the right-hand side of~\eqref{eq:tvol:3} is comparable to $m_\Sigma(A^\sigma_\Sigma\cap B_\Sigma(x,t))$, uniformly in $\eta$. On the other hand, in the current coordinates the ambient volume $m$ is comparable to $dm_{\Sigma_\eta}\,d\eta$. Therefore, since $m(A\triangle A^{\sigma})=0$, integrating \eqref{eq:tvol:3} gives
\begin{equation}\label{eq:tvol:4}
 m\!\left(A\cap\bigcup_{|\eta|<t}\pi_\eta^{\sigma}(B_\Sigma(x,t))\right)
 \asymp t^{d_{\sigma}}m_\Sigma(A^{\sigma}_\Sigma\cap B_\Sigma(x,t)).
\end{equation}

We claim that
\begin{equation}\label{eq:tvol:5}
 \bigcup_{|\eta|<C_0r}\pi_\eta^{\sigma}(B_\Sigma(x,C_0r))
 \ \subset\ B(x,r)\ \subset\
 \bigcup_{|\eta|<C_1r}\pi_\eta^{\sigma}(B_\Sigma(x,C_1r)).
\end{equation}
The sought inequality \eqref{eq:tvol:2} then follows  by intersecting \eqref{eq:tvol:5} with $A$ and applying \eqref{eq:tvol:4} to it at $t=C_0r$ and $t=C_1r$  (with adjusting the constants appropriately). 

Let us prove the claim.
For the first inclusion in \eqref{eq:tvol:5}, take $q\in B_\Sigma(x,C_0r)$ and $|\eta|<C_0r$. The local leaves of $\mathcal{F}^\sigma$ are graphs over $\eta$-space with uniformly bounded derivative, so $\dist(q,\pi_\eta^{\sigma}(q))\leq L|\eta|$ for some $L>0$. Hence
$$
\begin{aligned}
 \dist(x,\pi_\eta^{\sigma}(q))
 &\leq \dist(x,q)+\dist(q,\pi_\eta^{\sigma}(q))
 \leq \dist_\Sigma(x,q)+L|\eta|<(1+L)C_0r,
\end{aligned}
$$
where $\dist_\Sigma$ denotes the distance in $\Sigma$.
Taking $C_0<(1+L)^{-1}$ proves the first inclusion.

For the second inclusion in \eqref{eq:tvol:5}, take $y\in B(x,r)$, put $\eta=\operatorname{pr}_2(y)$, and let $q$ be the intersection of the local leaf of $\mathcal{F}^\sigma$ through $y$ with $\Sigma$. Thus $y=\pi_\eta^{\sigma}(q)$. Since $\operatorname{pr}_2$ is locally Lipschitz and $\operatorname{pr}_2(x)=0$, we have
\begin{equation}\label{eq:tvol:6}
 |\eta-0|\leq L_\eta\dist(x,y)<L_\eta r
\end{equation}
for some $L_\eta>0$. By the estimate for the first inclusion,
\begin{equation}\label{eq:tvol:7}
\begin{aligned}
 \dist(x,q)
 &\leq \dist(x,y)+\dist(y,q)
 \leq \dist(x,y)+L|\eta|
 <(1+LL_\eta)r.
\end{aligned}
\end{equation}
Near $x$, we have $\dist_\Sigma(x,q)\leq C'\dist(x,q)$ for some $C'>0$. Thus, by \eqref{eq:tvol:6} and \eqref{eq:tvol:7}, the second inclusion holds with $C_1=\max\{L_\eta,C'(1+L L_\eta)\}$.
\end{proof}

\begin{lem}\label{lem:transden}
Let $A$ be bi-essentially saturated and measurable, and let $\Sigma$ be a  transversal to $\mathcal{F}^{\s}$ as in Definition~\ref{def:stable-box}. Then we have 
\begin{equation}\label{eq:tden:1}
 \mathbf1_{\hat A}(x)=\mathbf1_{A^{\s}_\Sigma}(x)
 \qquad\text{for }m_\Sigma\text{-almost every }x\in\Sigma .
\end{equation}
\end{lem}

\begin{proof}
By the Lebesgue differentiation theorem, there exists a full $m_\Sigma$-measure set such that  every $x$ in this set satisfies
\begin{equation}\label{eq:tden:2}
 \lim_{t\downarrow0}
 \frac{m_\Sigma(A^{\s}_\Sigma\cap B_\Sigma(x,t))}
      {m_\Sigma(B_\Sigma(x,t))}
 =\mathbf1_{A^{\s}_\Sigma}(x).
\end{equation}
Fix such an $x$. Since $m(B(x,r))\asymp r^d$ and $m_\Sigma(B_\Sigma(x,C_1r))\asymp r^{d-d_{\s}}$, dividing the upper bound in \eqref{eq:tvol:2} by $m(B(x,r))$ gives
\begin{equation}\label{eq:tden:3}
 \frac{m(A\cap B(x,r))}{m(B(x,r))}
 \leq C'\frac{m_\Sigma(A^{\s}_\Sigma\cap B_\Sigma(x,C_1r))}
                  {m_\Sigma(B_\Sigma(x,C_1r))}.
\end{equation}
If $x\notin A^{\s}_\Sigma$, the right side tends to zero by \eqref{eq:tden:2}, so $\mathbf1_{\hat A}(x)=0=\mathbf1_{A^{\s}_\Sigma}(x)$. 
If $x\in A^{\s}_\Sigma$, then $(M\setminus A^{\s})\cap \Sigma $ has density zero at $x$ by~\eqref{eq:tden:2}. Applying~\eqref{eq:tden:3} to $M\setminus A$ with $M\setminus A^{\s}$ as an essential $\mathcal{F}^\s$-saturate, we find that $M\setminus A$ has ambient density zero at $x$. Hence $\mathbf1_{\hat A}(x)=1=\mathbf1_{A^{\s}_\Sigma}(x)$.
\end{proof}

\subsection{From departure tori to transversals: Proof of Proposition~\ref{prop:indicator}}

Fix a bi-essentially saturated measurable set $A$ and let $i(A)$ be given by Lemma~\ref{lem:torusval}. Let $\Sigma$ be any transversal as in Proposition~\ref{prop:indicator}. 

For $q\in\Sigma_{c,\tau}$, let $v=\pi_h^{\u}(q)\in V_h^-$. Taking the first coordinate in~\eqref{eq:kam:9}, we obtain $\rho_h(v)\in\Omega^-$. By~\eqref{eq:ind:2a}, we also have $\rho_h(v)\in\Omega_{c,\tau}$. Thus, $\rho_h(v)\in\Omega^-_{c,\tau}$ by~\eqref{eq:tval:1a}. Since $\rho_h=\operatorname{pr}_1\circ K_h^{-1}$ by Lemma~\ref{lem:kam-pair}\textup{(ii)}, it follows that
$$
 \pi_h^{\u}(\Sigma_{c,\tau})\subset K_h(\Omega^-_{c,\tau}\times\T^k).
$$

Since $K_h$ is a $C^1$ diffeomorphism by~\eqref{eq:kam:7}, it sends Lebesgue null sets to sets of zero induced volume in $\mathbb D_h$. Moreover, since $\Sigma$ is open in $\mathcal L_h^{\u}$, Lemma~\ref{lem:extension}\textup{(ii)} and Corollary~\ref{cor:hatT} imply that $\pi_h^{\u}|_\Sigma$ is a $C^1$ submersion. Hence the preimage of any such null set under $\pi_h^{\u}|_\Sigma$ has $m_\Sigma$-measure zero. Thus, by Lemma~\ref{lem:torusval},
$$
 \mathbf1_{\hat A}(v)=\mathbf1_{\hat A}\bigl(\pi_h^{\u}(q)\bigr)=i(A)
 \qquad\text{for }m_\Sigma\text{-almost every }q\in\Sigma_{c,\tau}.
$$

Since $v$ lies on an admissible torus, we have $v\in CB^-$ by Lemma~\ref{lem:cbtori} and $q\in W^{\u}_{\loc}(v;h)$ by~\eqref{eq:hatT:1}. Lemma~\ref{lem:leafden} therefore gives 
$$\mathbf1_{\hat A}(q)=\mathbf1_{\hat A}(v).$$

Finally, since $\Sigma$ is transverse to $\mathcal F^{\s}$, we can cover it by countably many open disks, each a transversal as in Definition~\ref{def:stable-box}. Applying~\eqref{eq:tden:1} on each disk, we obtain 
$$\mathbf1_{\hat A}(q)=\mathbf1_{A^{\s}_{\Sigma}}(q)=\mathbf1_{A^{\s}}(q)
\qquad\text{for }m_\Sigma\text{-almost every }q\in\Sigma_{c,\tau},$$ 
 which, together with the above identities, proves the proposition.

\par\Needspace{5\baselineskip}
\section{From KAM tori to the  stable $K$-property}\label{sec:global}

In this section, we prove  Theorems~\ref{thmmain:general},~\ref{thmmain:mass} and~\ref{thmmain:local-box}.

\subsection{Reduction to the saddle-center case: Proof of Theorem~\ref{thmmain:general}}\label{sec:reduction}

By \cite[Theorem~11 and Lemma~4.4]{BocVia:04}, any map in $\phs^r_\omega(M)$ admits a
 minimal partially hyperbolic splitting 
 such that $\dim E^\s=\dim E^\u$ and $E^\c$ is symplectic (i.e., $\omega|_{E^\c}$ is non-degenerate). Here, minimality means that the center bundle of any other partially hyperbolic splitting has dimension at least $\dim E^\c$.

A partially hyperbolic map $f$ is called \emph{accessible} if any two
points of $M$ can be joined by a finite concatenation of arcs, each
contained in a stable or unstable leaf of $f$. It is \emph{stably
accessible} if every sufficiently $C^1$-close symplectic diffeomorphism is also
accessible with respect to the continuation of the splitting.
Let  $\mathcal{V}\subset\phs^1_\omega(M) $ be an open set of constant minimal center rank $2k$.
By the main theorem of \cite{DolWil:03}, $\mathcal{V}$ contains a $C^1$-stably accessible map with respect to the minimal splitting. 
Thus, by shrinking $\mathcal{V}$, we may assume that all maps in $\mathcal{V}$ are accessible.

By \cite[Theorem~3.5]{AviBocWil:09},  every map in $\mathcal{V}$ can be perturbed to have a periodic point with exactly $2k$ multipliers on the unit circle. A further perturbation making those center multipliers distinct and nonreal then provides a saddle-center of rank $2k$ (see Section~\ref{sec:sclocal}). Such a perturbation can be constructed by localized Hamiltonian flows, see e.g. \citep[proof of Lemma~6.9, step~(3)]{LiTur:26} for the $k=1$ case. 
Therefore, we can take a map $f\in \mathcal{V}$ with a saddle-center $p$, as in Lemma~\ref{lem:radial}. Since $p$ does not have 1 as a multiplier, it persists.  The following result is then immediate.

\begin{lem}\label{lem:subsetO}
Let $\mathcal V\subset\phs^1_\omega(M)$ be a nonempty $C^1$-open set on which the minimal center rank is $2k$ for some $k\geq 1$. Then there exists a nonempty $C^1$-open set $\mathcal V'\subset\mathcal V$ in which every map is accessible with respect to the minimal splitting and has a saddle-center of rank $2k$.
\end{lem}

\begin{thm}\label{thm:minimal}
Let $\mathcal V'$ be as in Lemma~\ref{lem:subsetO}. There exist a nonempty $C^1$-open set $\mathcal O\subset\mathcal V'$ and an integer $r=r(\mathcal O)\geq 2$ for which maps with the $C^r$-stable $K$-property are $C^\infty$-dense in $\mathcal O\cap\phs^\infty_\omega(M)$.
\end{thm}

This theorem is proved in Sections~\ref{sec:criterion}--\ref{sec:proofmin}.

\begin{proof}[Proof of Theorem~\ref{thmmain:general}]
Take any nonempty open set $\mathcal{U}$ in $\phs^1_{\omega,2k}(M)$. Choose $f\in \mathcal{U}$ whose minimal center rank $2j$ is the smallest among all maps in $\mathcal{U}$. 
By the persistence of dominated splitting, $f$ has a neighborhood $\mathcal{V}\subset \mathcal{U}$   in which every map admits a partially hyperbolic splitting with center rank $2j$. By the choice of $j$, maps in $\mathcal{V}$  have constant minimal center rank $2j$.
If $j\geq 1$, we  obtain $\mathcal O$ and $r$ by applying Lemma~\ref{lem:subsetO} and Theorem~\ref{thm:minimal} with $j$ in place of $k$. If $j=0$, take $\mathcal O=\mathcal V$ and $r=2$. In this case, every $C^\infty$ map in $\mathcal O$ has the $C^2$-stable $K$-property as in the proof of Theorem~\ref{thmmain:density}. Since $\mathcal U$ is arbitrary, the union of all such $\mathcal O$ gives the set $\mathcal V_{2k}$ of Theorem~\ref{thmmain:general}.
\end{proof}

\subsection{A  criterion for the $K$-property}\label{sec:criterion}

The following criterion for the $K$-property (Lemma~\ref{lem:ergodicity}) uses a quantitative form of the Hopf argument and does not require symplecticity. 
Let $g$ be a $C^2$ partially hyperbolic diffeomorphism of $M$ preserving $m$. 
We call a finite concatenation of stable or unstable arcs an \emph{su-path} and  each of these arcs a \emph{leg}. We first compare the volumes of a bi-essentially saturated set in balls about the two endpoints of a leg.

For $\sigma\in\{\s,\u\}$, let $\pi\colon\Sigma_x\to\Sigma_y$ be a local holonomy along $\mathcal F^\sigma$ between $C^2$ transversals. Here and below, $\Sigma_x$ and $\Sigma_y$ denote transversals through $x$ and $y$, respectively, with $\pi(x)=y$. 
As in the proof of Lemma~\ref{lem:transvol}, in any sufficiently
small foliation box there exists a constant $C_{\mathrm{hol}}\geq 1$
such that
\begin{equation}\label{eq:trans:1}
 C_{\mathrm{hol}}^{-1}m_{\Sigma_x}(D)
 \leq m_{\Sigma_y}(\pi(D))\leq C_{\mathrm{hol}}\,m_{\Sigma_x}(D)
 \qquad\text{for every measurable }D\subset\operatorname{dom}\pi .
\end{equation}
By \cite[Theorem A]{PugShuWil:97}, both $\pi$ and $\pi^{-1}$ are H\"older continuous.

\begin{lem}\label{lem:transport}
Let $x,y$ be the endpoints of a leg in a single local leaf of $\mathcal F^\sigma$. If the holonomy from $\Sigma_x$ to $\Sigma_y$ is $\theta$-H\"older, $0<\theta\leq 1$, then there are constants $C,C'>0$ such that, for every bi-essentially saturated measurable set $A$ and all sufficiently small $r>0$,
\begin{equation}\label{eq:trans:2}
 m(A\cap B(x,r))\leq C r^{d_\sigma(1-\theta)}m\bigl(A\cap B(y,C'r^\theta)\bigr).
\end{equation}
\end{lem}

\begin{proof}
Let $\pi\colon\Sigma_x\to\Sigma_y$ be the holonomy along the leg, with $\pi(x)=y$. Take $C_0,C_1$ from Lemma~\ref{lem:transvol} so that they work on both transversals. Let $H$ be a H\"older constant of $\pi$ and put
$$
 C'=\frac{HC_1^\theta}{C_0},\qquad
 D_x=A^\sigma_{\Sigma_x}\cap B_{\Sigma_x}(x,C_1r).
$$
For sufficiently small $r>0$, the saturation property~\eqref{eq:ind:2} and the $\theta$-H\"older continuity of $\pi$ give
$$
 \pi(D_x)\subset A^\sigma_{\Sigma_y}\cap B_{\Sigma_y}(y,C_0C'r^\theta).
$$
Thus,
$$
\begin{aligned}
 m(A\cap B(x,r))
 &\leq C_1r^{d_\sigma}\,m_{\Sigma_x}(D_x)
 &&\text{(second inequality in \eqref{eq:tvol:2} at $x$)}\\
 &\leq C_1C_{\mathrm{hol}}r^{d_\sigma}\,m_{\Sigma_y}(\pi(D_x))
 &&\text{(first inequality in \eqref{eq:trans:1})}\\
 &\leq C_1C_{\mathrm{hol}}r^{d_\sigma}\,m_{\Sigma_y}\!\left(A^\sigma_{\Sigma_y}\cap B_{\Sigma_y}(y,C_0C'r^\theta)\right)
 &&\text{(inclusion for $\pi(D_x)$)}\\
 &\leq \frac{C_1C_{\mathrm{hol}}}{C_0(C')^{d_\sigma}}\,r^{d_\sigma(1-\theta)}m\bigl(A\cap B(y,C'r^\theta)\bigr)
 &&\text{(first inequality in \eqref{eq:tvol:2} at $y$).} \qedhere
\end{aligned}
$$
\end{proof}

\begin{lem}\label{lem:ergodicity}
Fix an integer $L\geq 1$, $0<\theta\leq 1$ and $\xi_*>0$ with $\xi_*\theta^L>d$. Suppose that for every bi-essentially saturated measurable set $A$ one can choose $A'\in\{A,M\setminus A\}$ and $x_*\in M$ such that
$$
 m(A'\cap B(x_*,r))=O(r^{\xi_*}).
$$
Suppose also that for $m$-almost every $y\in M$ there is an $su$-path from $y$ to $x_*$ with at most $L$ legs, each contained in a single local leaf and having $\theta$-H\"older holonomy. Then every bi-essentially saturated set has zero or full volume. In particular, $g$ has the $K$-property for $m$.
\end{lem}

\begin{proof}
Fix a bi-essentially saturated measurable set $A$ and choose $A'$ and $x_*$ as in the statement. Suppose that $m(A')>0$. By the Lebesgue density theorem and the hypothesis on $x_*$, we can choose a density point $y$ of $A'$ and an $su$-path from $y$ to $x_*$ with $n\leq L$ legs.

Since $r^{d_\sigma(1-\theta)}\leq 1$ for $0<r<1$, applying~\eqref{eq:trans:2} successively along this path gives, for all sufficiently small $r>0$,
$$
\begin{aligned}
 m(A'\cap B(y,r))
 &\leq C\,m\bigl(A'\cap B(x_*,C'r^{\theta^n})\bigr)
 =O\bigl(r^{\xi_*\theta^n}\bigr)
 =o(r^d),
\end{aligned}
$$
where $C,C'>0$ depend on the path, and the last equality follows from $\xi_*\theta^n\geq\xi_*\theta^L>d$. Since $m(B(y,r))\asymp r^d$, this contradicts the choice of $y$. Hence $m(A')=0$ and thus $m(A)\in\{0,1\}$. By~\cite[Proposition~5.1]{BriPes:74}, this applies to every set in the Pinsker $\sigma$-algebra of $g$, proving the $K$-property.
\end{proof}

\begin{rem}
By keeping the factor $r^{d_\sigma(1-\theta)}$ at each application of~\eqref{eq:trans:2} in the proof of Lemma~\ref{lem:ergodicity}, we can weaken the condition $\xi_*\theta^L>d$ of the lemma to 
$\theta^L \xi_*+(1-\theta^L)\cdot \min\{d_{\s},d_{\u}\}>d.$
We will not use this fact.
\end{rem}

\subsection{A volume estimate near a KAM torus}\label{sec:torusvol}
We next find the volume estimate at $x_*$ required in Lemma~\ref{lem:ergodicity}. To this end, we first construct a transversal $\Sigma$ as in Proposition~\ref{prop:indicator} using a fixed set of frequencies and angles, independent of the Diophantine constant $c$ and the map $h$. 

Fix $\tau>k+1$ and let $\mathcal U_c$ be as in Lemma~\ref{lem:kam-pair} for $c>0$ sufficiently small. For $h\in\mathcal U_c$, recall the $C^1$ diffeomorphism $K_h\colon\Omega\times\T^k\to\mathbb D_h^K$ in~\eqref{eq:kam:7} and the frequency pairing $\mathcal{R}_h\colon V_h^-\to\Omega^-\times\Omega^+$ in~\eqref{eq:kam:9}, where $\Omega^\pm$ are the frequency boxes chosen before~\eqref{eq:kam:3}.

Keeping $\Omega^+$ fixed, we may shrink $\Omega^-$ and choose an open disk $\Delta\subset\T^k$ about the angle of $q_-$, both independently of $c$, so that for each sufficiently small $c>0$, after shrinking $\mathcal U_c$,
$$
 K_h(\Omega^-\times\Delta)\subset V_h^-\qquad\text{for every }h\in\mathcal U_c.
$$
Indeed, at $K_h(\rho,\pp)$ the first coordinate in~\eqref{eq:kam:9} is $\rho$, and the second stays in $\Omega^+$ by the $C^1$ convergence of $K_h$ and $\mathcal{R}_h$ in the proof of Lemma~\ref{lem:kam-pair}.

Fix a small $\delta_{\u}>0$ independently of $c$. Denote by $W^{\u}_{\delta_{\u}}(v;\widehat T_h)$ the intrinsic open ball of radius $\delta_{\u}$ about $v$ in $W^{\u}_{\loc}(v;\widehat T_h)$, where $\widehat T_h$ is the extension in Corollary~\ref{cor:hatT}. Set
\begin{equation}\label{eq:torv:1}
\begin{aligned}
 \Sigma:=&\bigcup_{(\rho,\pp)\in \Omega^-\times\Delta}
 W^{\u}_{\delta_{\u}}\bigl(K_h(\rho,\pp);\widehat T_h\bigr)
 \subset\mathcal L_h^{\u}.
\end{aligned}
\end{equation}
The disk $\Sigma$ is open in $\mathcal L_h^{\u}$, which is of class $C^2$ by~\eqref{eq:ext:1} and \cite[Theorem~23]{DelDelSea:08}, since $\ell\geq4$. By Corollary~\ref{cor:hatT}, $\mathcal L_h^{\u}$ remains transverse to $E_h^{\s}$ near $\mathbb D_h$. Thus, for $\Omega^-$, $\Delta$ and $\delta_{\u}$ sufficiently small, $\Sigma$ is a transversal as in Definition~\ref{def:stable-box}. Since $\pi_h^{\u}(\Sigma)=K_h(\Omega^-\times\Delta)\subset V_h^-$, Proposition~\ref{prop:indicator} applies to $\Sigma$.

In \eqref{eq:torv:1}, we used the local unstable leaves of the extension $\widehat T_h$. For $\rho\in\Omega_{c,\tau}$, the torus $K_h(\rho,\T^k)$ is $T_h$-invariant by~\eqref{eq:kam:8}, and hence these leaves coincide with those of $h$ by~\eqref{eq:hatT:1}. Consequently,  $\Sigma_{c,\tau}$ in~\eqref{eq:ind:2a} is given by
\begin{equation}\label{eq:ind:3}
\begin{aligned}
 \Sigma_{c,\tau}=&\bigcup_{\substack{\rho\in \Omega^-_{c,\tau}\\
 \pp\in\Delta}}
 W^{\u}_{\delta_{\u}}\bigl(K_h(\rho,\pp);h\bigr)
 \subset\Sigma.
\end{aligned}
\end{equation}

\begin{lem}\label{lem:torusvol}
Fix $k<\tau_0<\tau$ and $\pp_*\in\Delta$. There exists $\rho_*\in \Omega^-$ such that the following holds for every sufficiently small $c>0$ and every $h\in\mathcal U_c$. The point $x_*:=K_h(\rho_*,\pp_*)$ lies on an admissible torus, and for every bi-essentially saturated measurable set $A$ one can choose $A'\in\{A,M\setminus A\}$ such that
\begin{equation}\label{eq:gen:6}
 m(A'\cap B(x_*,r))=O(r^{\xi_*}),\qquad
 \xi_*=d-1+\frac{\tau-k+1}{\tau_0+1}.
\end{equation}
\end{lem}

\begin{proof}
For sufficiently small $c_0>0$, applying~\eqref{eq:gen:2} with $P=\Omega^-$ and $\beta=\tau_0$ allows us to choose
$$
 \rho_*\in\Omega^-\cap\dc(c_0,\tau_0).
$$
Fix $0<c<c_0/2$ and $h\in\mathcal U_c$. Since $\tau>\tau_0$, we have $\rho_*\in\Omega_{c,\tau}$ by~\eqref{eq:kam:5} and~\eqref{eq:kam:6}. Hence $x_*$ lies on an admissible torus and belongs to $\Sigma_{c,\tau}$ by~\eqref{eq:ind:3}.

Let $A$ be a bi-essentially saturated measurable set and let $i(A)$ be given by Proposition~\ref{prop:indicator}. Take $A'=A$ if $i(A)=0$ and $A'=M\setminus A$ if $i(A)=1$, with the corresponding essential $\mathcal F^{\s}$-saturates $A^{\s}$ and $M\setminus A^{\s}$, respectively. By~\eqref{eq:ind:4},
$$
 m_\Sigma\bigl((A')^{\s}\cap\Sigma_{c,\tau}\bigr)=0.
$$
Hence the upper bound in~\eqref{eq:tvol:2} gives, for all sufficiently small $r>0$,
$$
 m(A'\cap B(x_*,r))\leq C_1r^{d_{\s}}\,
 m_\Sigma\bigl(B_\Sigma(x_*,C_1r)\setminus\Sigma_{c,\tau}\bigr).
$$

As shown in the proof of Proposition~\ref{prop:indicator}, $\pi_h^{\u}|_\Sigma$ is a $C^1$ submersion. Since $\rho_h=\operatorname{pr}_1\circ K_h^{-1}$ by Lemma~\ref{lem:kam-pair}\textup{(ii)} and $K_h$ is a $C^1$ diffeomorphism, the composition $\rho_h\circ(\pi_h^{\u}|_\Sigma)$ is also a $C^1$ submersion. Since   the composition sends $x_*$ to $\rho_*$, it follows  that the components of $\rho_h\circ(\pi_h^{\u}|_\Sigma)$  can be completed to local $C^1$ coordinates on $\Sigma$ near $x_*$.

On the one hand, for a point in $B_\Sigma(x_*,C_1r)$, its frequency lies in the Euclidean ball $B_{\R^k}(\rho_*,C'r)$ for some $C'>0$, and each of the remaining $d-d_{\s}-k$ coordinates varies over an interval of length $O(r)$. On the other hand, by~\eqref{eq:ind:2a} and~\eqref{eq:kam:6}, a point of $\Sigma$ lies outside $\Sigma_{c,\tau}$ precisely when its frequency lies outside $\dc(c,\tau)$. Therefore, integrating in these coordinates gives
\begin{equation}\label{eq:torusvol:1}
 m(A'\cap B(x_*,r))\leq Cr^{d-k}
 \left|B_{\R^k}(\rho_*,C'r)\setminus\dc(c,\tau)\right|.
\end{equation}

It remains to estimate the measure on the right-hand side of \eqref{eq:torusvol:1}. By~\eqref{eq:kam:5}, the frequencies outside $\dc(c,\tau)$ lie in strips of the form
$$
 |b\cdot\rho-\ell|<cq^{-\tau},\qquad
 b\in\Z^k\setminus\{0\},\quad q=|b|_\infty,\quad \ell\in\Z.
$$
Suppose that such a strip meets $B_{\R^k}(\rho_*,r)$ at some $\rho$. Since $\rho_*\in\dc(c_0,\tau_0)$ and $c<c_0/2$, we have
$$
\begin{aligned}
 c_0q^{-\tau_0}
 \leq |b\cdot\rho_*-\ell|
 \leq |b\cdot(\rho_*-\rho)|+|b\cdot\rho-\ell|
 \leq kqr+cq^{-\tau}
 \leq kqr+\tfrac12 c_0q^{-\tau_0}.
\end{aligned}
$$
It follows that
\begin{equation}\label{eq:gen:4}
 q\geq Q_r:=\left(\frac{c_0}{2kr}\right)^{1/(\tau_0+1)},
 \qquad |b\cdot\rho_*-\ell|\leq 2kqr.
\end{equation}

\par\Needspace{5\baselineskip}
For each integer $q\geq Q_r$, there are at most $2k(2q+1)^{k-1}=O(q^{k-1})$ vectors $b\in\Z^k$ with $|b|_\infty=q$. For each such $b$, the possible integers $\ell$ lie in an interval of length $4kqr$ by~\eqref{eq:gen:4}, and their number is at most $1+4kqr=O(q/Q_r)$, since $q\geq Q_r$ and $rQ_r\to0$. 

For each such $b$, fix an index $i$ with $|b_i|=q$. With the other components of $\rho$ fixed, the strip restricts its $i$th component to an interval of length $2cq^{-\tau-1}$. Hence the intersection of the strip with the ball has volume at most $(2r)^{k-1}2cq^{-\tau-1}$. Summing over $b$ and $\ell$ and using integral comparison for $\tau>k$, we obtain
\begin{equation}\label{eq:gen:5}
\begin{aligned}
 |B_{\R^k}(\rho_*,r)\setminus\dc(c,\tau)|
 &\leq C''\sum_{q\geq Q_r}q^{k-1} \cdot \dfrac{q}{Q_r} \cdot(2r)^{k-1}2cq^{-\tau-1}\\
 &\leq C''cr^{k-1}Q_r^{-1}\sum_{q\geq Q_r}q^{k-\tau-1}\\
 &\leq C''cr^{k-1}Q_r^{k-\tau-1}\\
 &\leq C''r^{\,k-1+(\tau-k+1)/(\tau_0+1)},
\end{aligned}
\end{equation}
where $C''>0$ is a constant that may change from line to line, and the last inequality uses~\eqref{eq:gen:4}. The sought estimate~\eqref{eq:gen:6} then follows by applying~\eqref{eq:gen:5} with $C'r$ in place of $r$ and substituting the result into \eqref{eq:torusvol:1}.
\end{proof}

\subsection{Stable $K$-property: Proof of Theorem~\ref{thm:minimal}}\label{sec:proofmin}

\begin{lem}\label{lem:access}
Let $\mathcal V'$ be as in Lemma~\ref{lem:subsetO}. Then $\mathcal V'$ contains a nonempty $C^1$-open subset $\mathcal O$ for which there exist an integer $L\geq 1$ and constants $\delta>0$ and $0<\theta<1$ such that the following hold for every $f\in\mathcal O$.
\begin{enumerate}[label=\textup{(\roman*)},nosep]
\item Any two points of $M$ can be joined by an $su$-path with at most $L$ legs, each of length at most $\delta$ and contained in a single local leaf of a foliation box as in Definition~\ref{def:stable-box}.
\item If $f$ is $C^2$, the holonomy along each such leg between sufficiently small smooth transversals is $\theta$-H\"older. The H\"older constant may depend on $f$ and the transversals.
\end{enumerate}
\end{lem}

\begin{proof}[Proof of Lemma~\ref{lem:access}]
The local stable and unstable leaves depend continuously in the $C^1$ topology on the map and the base point. By compactness, after shrinking $\mathcal V'$, we can choose $0<\delta<1$ so that every closed  leaf ball of radius $\delta$ lies in a single local leaf of a foliation box as in Definition~\ref{def:stable-box}.

For each integer $L\geq 1$, let $\mathcal V'_{L,\delta/2}$ consist of the maps in $\mathcal V'$ for which any two points of $M$ can be joined by an $su$-path with at most $L$ legs, each of which has length less than $\delta/2$. 
For every $f\in\mathcal V'$,  it follows from accessibility and \cite[Lemma~4.5]{Wil:13} that both the number and the lengths of the legs used to join any two points are bounded. Subdividing the legs if necessary, we obtain
$$
 \mathcal V'=\bigcup_{L\geq 1}\mathcal V'_{L,\delta/2}.
$$
Thus, by the Baire category theorem, there exists $L$ such that   the closure of $\mathcal V'_{L,\delta/2}$ in $\mathcal V'$ contains a nonempty $C^1$-open set $\mathcal O$.  

Take any $f\in\mathcal O$ and  $f_j\in\mathcal V'_{L,\delta/2}$ converging to $f$ in the $C^1$ topology. Fix $x,y\in M$. For each $j$, choose an $su$-path for $f_j$ from $x$ to $y$ with at most $L$ legs of length less than $\delta/2$. By passing to a subsequence, we may assume that these paths have the same sequence of stable and unstable directions and that all their vertices converge.  By $C^1$ continuity of the local leaves, any two consecutive limit vertices either coincide or can be joined in the corresponding local leaf of $f$ by an arc of length less than $\delta$. This proves (i).
Finally, after shrinking $\mathcal O$, the assertion of (ii) follows from the strict $\theta$-pinching inequalities (3) and Theorem~A of \cite{PugShuWil:97}.
\end{proof}

\begin{proof}[Proof of Theorem~\ref{thm:minimal}]
Let $\mathcal O,L,\delta,\theta$ be as in Lemma~\ref{lem:access}. Recall that the Diophantine exponent $\tau>k+1$ in Sections~\ref{sec:persistence} and~\ref{sec:torusvol} was arbitrary. Fix $\tau_0>k$ and choose $\tau>\max\{k+1,\tau_0\}$ such that
\begin{equation}\label{eq:gen:3}
 \left(d-1+\frac{\tau-k+1}{\tau_0+1}\right)\theta^L>d.
\end{equation}
Thus, the exponent $\xi_*$ in~\eqref{eq:gen:6} satisfies the condition of Lemma~\ref{lem:ergodicity}, i.e., $\xi_*\theta^L>d$. Fix $\ell=\ell(\tau)$ and $r=r(k,\tau)$ as in Lemma~\ref{lem:kam-pair}. Note that all these choices are the same throughout $\mathcal O$.

Take any $f\in\mathcal O\cap\phs^\infty_\omega(M)$ and any integer $r'\geq r$. By the choice of $\mathcal V'$,  the map $f$ has a saddle-center of rank $2k$. 
Applying Lemmas~\ref{lem:radial},~\ref{lem:extension},~\ref{lem:connection} and~\ref{lem:freqpair} successively, we obtain a smooth map $g\in\mathcal O$ arbitrarily $C^{r'}$-close to $f$ satisfying the hypotheses of Lemma~\ref{lem:kam-pair}. For sufficiently small $c>0$, take the neighborhood $\mathcal U_c$ of $g$ given by Lemma~\ref{lem:kam-pair}. Shrink $\mathcal U_c$ as in Section~\ref{sec:torusvol} and so that $\mathcal U_c\subset\mathcal O$.

 Fix any $h\in\mathcal U_c$. By Lemma~\ref{lem:torusvol}, there exists $x_*\in M$ such that, for every bi-essentially saturated measurable set $A$, estimate~\eqref{eq:gen:6} holds for some $A'\in\{A,M\setminus A\}$ with $\xi_*\theta^L>d$. By Lemma~\ref{lem:access}, every $y\in M$ can be joined to $x_*$ by an $su$-path as required in Lemma~\ref{lem:ergodicity}. Thus $h$ has the $K$-property.  Since $h\in\mathcal U_c$ was arbitrary, $g$ has the $C^r$-stable $K$-property. Since $r'\geq r$ was arbitrary, this proves the required $C^\infty$ density.
\end{proof}

\begin{rem}
If accessibility holds uniformly in a $C^1$-neighborhood of $f\in\mathcal V'$, then $\mathcal O$ in Theorem~\ref{thm:minimal} can be chosen to contain $f$. Indeed, in this case Lemma~\ref{lem:access}\textup{(i)} holds in a neighborhood of $f$ by subdividing the legs if necessary.
\end{rem}

\subsection{Ergodic components under perturbations: Proofs of Theorems~\ref{thmmain:mass} and~\ref{thmmain:local-box}}\label{sec:components}

We first prove the theorems by the following result, whose proof is given in Section~\ref{sec:ergocomp}.

\begin{lem}\label{lem:mass}
Fix $\tau>k+1$ and let $g$ satisfy the conditions of Lemma~\ref{lem:kam-pair}. There exists a nonempty open set $U\subset M$ with the following property. For every sufficiently small $c>0$, we can shrink the $C^{r}$ neighborhood $\mathcal U_c$ of $g$ given by Lemma~\ref{lem:kam-pair} so that every $h\in\mathcal U_c$ has an ergodic component $Y_h$ satisfying $m(U\setminus Y_h)=O(c)$ uniformly in $h$.
\end{lem}

 Note that no accessibility is required in the lemma.

\begin{proof}[Proof of Theorem~\ref{thmmain:mass}]
Let $\mathcal O$ be a neighborhood constructed in the proof of Theorem~\ref{thmmain:general}. Suppose first that $2k$ is the minimal center rank on $\mathcal O$.

In the proof of Theorem~\ref{thm:minimal}, choose $\tau\geq k+2$ sufficiently large so that inequality~\eqref{eq:gen:3} holds. Let $\mathcal O'$ be the set of all maps $g$ so obtained. By Remark~\ref{rem:ell}, we have $\ell(\tau)\geq\ell(k+2)$, so the same extension $\widehat T$ satisfies~\eqref{eq:ext:1} with $\ell=\ell(k+2)$. As a result, every $g\in\mathcal O'$ satisfies the hypotheses of Lemma~\ref{lem:kam-pair} with  $\tau = k+2$, and hence those of Lemma~\ref{lem:mass}. We shall show that in this case any integer $s(k)\geq r(k,k+2)$ works for Theorem~\ref{thmmain:mass}, where $r(k,k+2)$ is given by Lemma~\ref{lem:kam-pair}.

Fix $g\in\mathcal O'$ and $\eps>0$. Let $U$ be the open set given by Lemma~\ref{lem:mass} for this exponent. For each integer $N\geq 1$, denote
$$
 U_N(h):=\bigcup_{|i|\leq N}h^i(U).
$$
Since $g$ is ergodic and $m(U)>0$, we have $m(U_N(g))\to 1$ as $N\to\infty$. For a sufficiently large $N$, we can find a compact subset of $U_N(g)$ which has measure greater than $1-\eps/2$ and lies in $U_N(h)$ for every $C^1$-close $h$. Thus
\begin{equation}\label{eq:mass:7}
 m(U_N(h))>1-\eps/2.
\end{equation}
With $N$ fixed, by Lemma~\ref{lem:mass} we can choose $c>0$ sufficiently small so that every symplectic diffeomorphism $h$ sufficiently $C^{s(k)}$-close to $g$ has an ergodic component $Y_h$ satisfying
$$
 (2N+1)m(U\setminus Y_h)<\eps/2.
$$
By~\eqref{eq:mass:7} and invariance of $m$ and $Y_h$ under $h$, we obtain
\begin{equation}\label{eq:mass:8}
\begin{aligned}
 m(M\setminus Y_h)
 &\leq m(M\setminus U_N(h))+\sum_{i=-N}^N m(h^i(U)\setminus Y_h)\\
 &=m(M\setminus U_N(h))+(2N+1)m(U\setminus Y_h)
 <\eps.
\end{aligned}
\end{equation}

If $2k$ is not minimal, let $2j$ be the minimal center rank on $\mathcal O$. For $1\leq j<k$, the same argument gives the conclusion at order $r(j,j+2)\geq 2$. For $j=0$, the Anosov case of Theorem~\ref{thmmain:general} gives $Y_h=M$ for every $h$ sufficiently $C^2$-close to $g$. Thus, it suffices in all cases to take
\begin{equation*}
 s(k):=\max_{1\leq j\leq k}r(j,j+2).\qedhere
\end{equation*}
\end{proof}

\begin{proof}[Proof of Theorem~\ref{thmmain:local-box}]
Take any $f\in\phs^\infty_{\omega,2k}(M)$ having a saddle-center
of rank $2k$. Since $2k$ is necessarily the minimal center
rank, the center bundle is symplectic by
Section~\ref{sec:reduction}.
Fix $\tau=k+2$ and take $\ell=\ell(\tau)$ and $r=r(k,\tau)$ as in Lemma~\ref{lem:kam-pair}. Take any integer $r'\geq r$.

 Applying Lemmas~\ref{lem:radial},~\ref{lem:extension},~\ref{lem:connection} and~\ref{lem:freqpair} successively, we obtain a map $g\in\phs^\infty_{\omega,2k}(M)$ arbitrarily $C^{r'}$-close to $f$ satisfying the hypotheses of Lemma~\ref{lem:kam-pair}, and hence those of Lemma~\ref{lem:mass}.
Let $U$ be the nonempty open set given by Lemma~\ref{lem:mass}. Take any $\eps>0$. By Lemma~\ref{lem:mass}, we can choose $c>0$ sufficiently small so that every $h\in\mathcal U_c$ has an ergodic component $Y_h$ satisfying
$$
 m(U\cap Y_h)>(1-\eps)m(U).
$$
This holds for every symplectic diffeomorphism $h$ sufficiently $C^{r}$-close to $g$.

Now take $h=g$. For $\eps=1/2$, take an ergodic component $Y_g^*$ with $m(U\cap Y_g^*)>m(U)/2$. For each $0<\eps<1/2$, choose an ergodic component $Y_g$ with $m(U\cap Y_g)>(1-\eps)m(U)$. Then
$
 m( Y_g\cap Y_g^*)>0.
$
Since $Y_g\cap Y_g^*$ is $g$-invariant, ergodicity gives $Y_g=Y_g^*$ modulo $m$. Thus $m(U\setminus Y_g^*)<\eps m(U)$ for every $0<\eps<1/2$. Letting $\eps\to0$, we obtain $m(U\setminus Y_g^*)=0$.
Since $r'\geq r$ was arbitrary, the map $g$ can be taken $C^\infty$-close to $f$.
\end{proof}

\subsubsection{Constructing an ergodic component: Proof of Lemma~\ref{lem:mass}}\label{sec:ergocomp}

 Let $g$ be a $C^2$ partially hyperbolic diffeomorphism of $M$. We first show that the holonomy bound~\eqref{eq:trans:1} holds uniformly for nearby maps.

\begin{lem}\label{lem:holonomy}
For every $\alpha_0>0$, there exist constants $\delta_0>0$, $C_{\mathrm{hol}}\geq 1$ and a $C^2$ neighborhood $\mathcal{U}$ of $g$ with the following property.
Let $h\in \mathcal{U}$ and let $U$ be a stable foliation box for $h$ as in Definition~\ref{def:stable-box} with $\operatorname{diam}U<\delta_0$. If two transversals $\Sigma_x,\Sigma_y\subset U$ satisfy
$$
 \angle(T_z\Sigma,E_h^{\s}(z))\geq\alpha_0
 \qquad\text{for every }z\in\Sigma,\quad
 \Sigma\in\{\Sigma_x,\Sigma_y\},
$$
then the stable holonomy $\pi\colon\Sigma_x\to\Sigma_y$ satisfies~\eqref{eq:trans:1}.
\end{lem}

\begin{proof}[Proof of Lemma~\ref{lem:holonomy}]
Recall that for a fixed $C^2$ partially hyperbolic diffeomorphism, the estimate~\eqref{eq:trans:1} used in the proof of Lemma~\ref{lem:transvol} holds uniformly over all sufficiently small stable foliation boxes and all pairs of transversals satisfying the given angle bound. We obtain uniformity in $h$ by applying this estimate to a single skew product.

It suffices to prove the upper bound in~\eqref{eq:trans:1}, since applying it to $\pi^{-1}$ and $\pi(D)$ gives the lower bound. We prove it by contradiction. Suppose that the upper bound fails to hold uniformly for some $\alpha_0>0$. Then for each $n\geq 1$, we can find a diffeomorphism $h_n$ at $C^2$ distance less than $2^{-4n}$ from $g$ and a stable foliation box $U$ for $h_n$ of diameter less than $2^{-n}$ in which
\begin{equation}\label{eq:holo:1}
 m_{\Sigma_y}(\pi(B))>n\, m_{\Sigma_x}(B)
\end{equation}
for some transversals $\Sigma_x,\Sigma_y$ satisfying the given angle bound and some measurable $B\subset\operatorname{dom}\pi$.

Fix a smooth Riemannian metric on $M$ and denote its exponential map by $\exp$. Let $\chi$ be a smooth cut-off function supported in $(-1/4,1/4)$ and equal to one on $[-1/8,1/8]$. For $t\in\mathbb{S}^1$, represented by $0\leq t<1$, and $N$ sufficiently large, define
$$
 g_t(x)=\exp_{g(x)}\left(\sum_{n\geq N}\chi(2^nt-1)\exp_{g(x)}^{-1}(h_n(x))\right).
$$
The $C^2$ norm of the $n$-th summand in $(x,t)$ is $O(2^{2n}2^{-4n})=O(2^{-2n})$. Hence the series converges absolutely in $C^2$. 

As $N\to\infty$, the skew product
$
G: (x,t)\longmapsto(g_t(x),t)
$
converges in $C^1$ to $g\times\mathrm{id}$. Since $g\times\mathrm{id}$ is partially hyperbolic with the circle direction in the center, so is $G$  for all  sufficiently large $N$. The estimate~\eqref{eq:trans:1} applies to $G$  since it does not require preservation of volume.

For each $n\geq N$, let
$$
 I_n=\{t:|2^nt-1|<1/8\}.
$$
The cut-off functions have pairwise disjoint supports, so $g_t=h_n$ on $I_n$. Thus $U\times I_n$ is a stable foliation box for the skew product, and the stable holonomy from $\Sigma_x\times I_n$ to $\Sigma_y\times I_n$ is $\pi\times\mathrm{id}$. Since the circle direction is orthogonal to $TM$ in the product metric, the angles are unchanged. Moreover, by \eqref{eq:holo:1}, we have
$$
\begin{aligned}
 m_{\Sigma_y\times I_n}(\pi(B)\times I_n)
 &=|I_n|\,m_{\Sigma_y}(\pi(B))
 >n\,m_{\Sigma_x\times I_n}(B\times I_n).
\end{aligned}
$$
Since $\operatorname{diam}(U\times I_n)\to 0$ as $n\to\infty$, this contradicts~\eqref{eq:trans:1} for the fixed skew product.
\end{proof}

\begin{proof}[Proof of Lemma~\ref{lem:mass}]
We first construct an  ergodic component $Y_h$.
For sufficiently small $c>0$ and $h\in\mathcal U_c$, take $\Sigma$ and $\Sigma_{c,\tau}$ as in Section~\ref{sec:torusvol} (see~\eqref{eq:torv:1} and~\eqref{eq:ind:3}).
We claim that $m_\Sigma(\Sigma_{c,\tau})>0$. 
By~\eqref{eq:ind:3}, it suffices to show that the base $K_h(\Omega^-_{c,\tau}\times\Delta)$ of $\Sigma_{c,\tau}$ has positive induced volume, or, $|\Omega^-_{c,\tau}|>0$ since $K_h$ is a diffeomorphism. This holds for all small $c$ since $|\Omega^-\setminus\Omega_{c,\tau}|=O(c)$ by~\eqref{eq:gen:2}.

For $h=g$, formula~\eqref{eq:kam:7} gives $K_g(\nu,\pp)=(\rho^{-1}(\nu),\pp)$. Since $\Omega^-$, $\Delta$ and $\delta_{\u}$ were chosen independently of $c$, so is the transversal $\Sigma$ in~\eqref{eq:torv:1}. With the slices $\Sigma_\eta$ fixed at $g$ as in the proof of Lemma~\ref{lem:transvol}, the $C^1$ convergence in Corollary~\ref{cor:hatT} and the continuity of $E_h^{\s}$ give a uniform positive lower bound $\alpha_0$ on the angles of $\Sigma$ and $\Sigma_\eta$ with $E_h^{\s}$.

Take the stable foliation box sufficiently small so that  Lemma~\ref{lem:holonomy}  applies with the above angle bound $\alpha_0$. Up to shrinking $\Sigma$ and $\mathcal U_c$, we can find $\delta_{\s}>0$ independently of $c$ such that the stable holonomy $\pi_\eta^{\s}\colon\Sigma\to\Sigma_\eta$ is defined throughout $\Sigma$ for every $h\in\mathcal U_c$ and $|\eta|<\delta_{\s}$. Denote
\begin{equation}\label{eq:mass:1}
 X_h:=\bigcup_{|\eta|<\delta_{\s}}\pi_\eta^{\s}(\Sigma_{c,\tau}).
\end{equation}
By Lemma~\ref{lem:holonomy}, the bounds~\eqref{eq:trans:1} for $\pi_\eta^{\s}$ are uniform in $c$, $h$ and $\eta$. Thus, for every Borel set $B\subset\Sigma$, we have
\begin{equation}\label{eq:mass:2}
 m\!\left(\bigcup_{|\eta|<\delta_{\s}}\pi_\eta^{\s}(B)\right)
 \asymp\int_{|\eta|<\delta_{\s}} m_\Sigma(B)\,d\eta
 \asymp\delta_{\s}^{d_{\s}}m_\Sigma(B).
\end{equation}
Taking $B=\Sigma_{c,\tau}$ in~\eqref{eq:mass:2} gives $m(X_h)>0$.

Take any $h$-invariant measurable set $A$. By~\eqref{eq:ind:4} of Proposition~\ref{prop:indicator}, the Borel set
$$
 B':=\{q\in\Sigma_{c,\tau}:\mathbf1_{A^{\s}}(q)\ne i(A)\}
$$
satisfies $m_\Sigma(B')=0$. Since $A^{\s}$ is saturated by stable leaves, applying~\eqref{eq:mass:2} to $B'$ gives
$
 \mathbf1_{A^{\s}}(q)=i(A)
$
for $m$-almost every $q\in X_h$.
Since $m(A\triangle A^{\s})=0$ by~\eqref{eq:ind:2}, we obtain
\begin{equation}\label{eq:mass:3}
 m(A\cap X_h)=0\quad\text{if }i(A)=0,\qquad
 m(X_h\setminus A)=0\quad\text{if }i(A)=1.
\end{equation}

 Denote
\begin{equation}\label{eq:mass:4}
 Y_h:=\bigcup_{j\in\Z}h^j(X_h).
\end{equation}
Then $h(Y_h)=Y_h$ and $m(Y_h)\geq m(X_h)>0$. Since $h$ preserves $m$, it follows from \eqref{eq:mass:3} that $h|_{Y_h}$ is ergodic for $m|_{Y_h}/m(Y_h)$.

What remains is to find the set $U$.
By continuity,  we can fix an open ball $U\subset M$ whose closure lies in the interior of $\bigcup_{|\eta|<\delta_{\s}}\pi_\eta^{\s}(\Sigma)$ for all $h\in \mathcal{U}_c$. 
Let $D_c:=\Sigma\setminus\Sigma_{c,\tau}$. By~\eqref{eq:ind:2a} and~\eqref{eq:torv:1}, $D_c$ consists precisely of the points of $\Sigma$ with frequencies in $\Omega^-\setminus\Omega_{c,\tau}$. Thus, integrating as in the derivation of~\eqref{eq:torusvol:1}, we obtain
\begin{equation}\label{eq:mass:4a}
 m_\Sigma(D_c)\leq C_1|\Omega^-\setminus\Omega_{c,\tau}|,
\end{equation}
where $C_1>0$ can be chosen independently of $c$ and $h$ by the $C^1$ convergence of $K_h$ and $\pi_h^{\u}$ in~\eqref{eq:kam:7} and Corollary~\ref{cor:hatT}, respectively.

Since $U\subset\bigcup_{|\eta|<\delta_{\s}}\pi_\eta^{\s}(\Sigma)$, it follows from~\eqref{eq:mass:1} and~\eqref{eq:mass:4} that
\begin{equation}\label{eq:mass:5}
 U\setminus Y_h\subset\bigcup_{|\eta|<\delta_{\s}}\pi_\eta^{\s}(D_c).
\end{equation}
Applying~\eqref{eq:mass:2} to the right-hand side of~\eqref{eq:mass:5} and using \eqref{eq:mass:4a} and~\eqref{eq:gen:2}, we obtain
\begin{equation*}
 m(U\setminus Y_h)\leq C_2|\Omega^-\setminus\Omega_{c,\tau}|\leq C_2C_1c,
\end{equation*}
where   $C_2>0$ is independent of $c$ and $h$.
\end{proof}

\begin{rem}\label{rem:kcomp}
The estimates in Theorem~\ref{thmmain:local-box} also hold for $K$-components of $g^{n_p}$ and $h^{n_p}$, where $n_p$ is the least period of the saddle-center $p$. It suffices to modify the proof of Lemma~\ref{lem:mass} by considering sets $A$ in the Pinsker $\sigma$-algebra of $T_h=h^{n_p}$ and observing that $i(T_h^{-1}(A))=i(A)$ since $T_h$ acts by translation on each KAM torus. 
In Theorem~\ref{thmmain:mass}, since $g$ has the $K$-property, $T_g$ is ergodic, and the argument in~\eqref{eq:mass:7}--\eqref{eq:mass:8} applies to $T_g$ and $T_h$. We can further obtain a $K$-component of $h$ itself, since a $K$-component of $h^{n_p}$ of volume greater than $1/2$ is necessarily $h$-invariant modulo $m$.
\end{rem}

\appendix
\section{Creating  non-resonance and twist: Proof of Lemma~\ref{lem:radial}}\label{app:proof}

Denote $T:=f^{n_p}$. 
We prove the lemma in four steps.

\noindent\textbf{(1) A non-resonant rotation vector.}
Take a $C^{r'}$ neighborhood $\mathcal U$ of $f$.
Since the center multipliers are simple and nonreal,  we can
choose Darboux coordinates $(z,\eta)$ centered at $p$ in which the
center block of $DT(p)$ acts by $z_j\mapsto e^{2\pi\mathrm i\alpha_j}z_j$,
where  the signs of the $\alpha_j$ are chosen accordingly.

Define
$K_\beta(I)=2\pi\beta\cdot I$ with a small vector $\beta\in\R^k$,
where $I_j=|z_j|^2/2$. Multiply $K_\beta$ by a fixed smooth
cut-off function equal to $1$ near $p$ and supported in a sufficiently small
neighborhood of $p$. The resulting function defines a Hamiltonian flow whose time-1 map $\Phi_\beta$ is given by
$$
(z_1,\ldots,z_k,\eta)\mapsto
\bigl(e^{2\pi\mathrm i\beta_1}z_1,\ldots,
      e^{2\pi\mathrm i\beta_k}z_k,\eta\bigr).
$$
The map $f_\beta:=f\circ\Phi_\beta$ agrees with $f$ on the orbit of $p$
and satisfies $f_\beta^{n_p}=T\circ\Phi_\beta$ near $p$. Thus $p$ remains a saddle-center for $f_\beta$, with rotation
vector $\alpha+\beta$ and the same hyperbolic multipliers as for $f$.
Since  $f_\beta\to f$ in $C^{r'}$ as $\beta\to 0$, we can take sufficiently small $\beta$ such that $f_\beta\in\mathcal U$ and $\alpha+\beta$ is non-resonant.

For simplicity, in the rest of the proof, we still write $f$, $T$ and $\alpha$ for $f_\beta$,
$f_\beta^{n_p}$ and $\alpha+\beta$, respectively.
Take a  neighborhood $U$ of $p$ so that
$U,f(U),\ldots,f^{n_p-1}(U)$ are pairwise disjoint. 
The remaining perturbations can be taken within $\mathcal U$, with
support in $U$, and preserve the hyperbolic multipliers of $T$.

\noindent\textbf{(2) The twist condition.}
Fix an integer $N>r'+2$. 
By \cite{HirPugShu:77},  the dominated splitting gives a
locally invariant disk $\mathbb D_{\loc}$ through $p$ which is tangent
to $E^{\c}(p)$. Since the center multipliers of $p$ have modulus 1, the spectral gap allows us to choose  $\mathbb D_{\loc}$ with  arbitrarily high finite regularity; we take it larger than $N+4$. Since $E^{\c}(p)$ is symplectic, the restriction $\omega|_{\mathbb D_{\loc}}$ is non-degenerate near $p$.

Since $\alpha$ is
nonresonant, it follows from the finite Birkhoff normal form \cite[Section~1.1]{Kri:22} that (after fixing the signs of $\alpha_j$) there exists  a  $C^{N+4}$ symplectic chart with Darboux coordinates $(x_1,y_1,\ldots,x_k,y_k)$ on the disk,
centered at $p$, such that $T|_{\mathbb D_{\loc}}$ satisfies
$$
(T|_{\mathbb D_{\loc}}(z))_j
=e^{2\pi  i\,\partial_{I_j}P_0(I)}z_j+O(|z|^{N+1}),
\qquad I_j=\frac{|z_j|^2}{2},\quad j=1,\ldots,k,
$$
where  $z_j=x_j+\mathrm i y_j$, $P_0$ is a real polynomial and $\nabla P_0(0)\equiv\alpha\pmod{\mathbb Z^k}$. The goal is to create the twist, i.e., to make $D^2 P(0)$ invertible, and to obtain an invariant center disk $\mathbb{D}$, i.e., to kill the error term $O(|z|^{N+1})$.

Extend the Darboux coordinates on $\mathbb D_{\loc}$  to a symplectic chart on a tubular neighborhood of the disk so that it is given by $\eta=0$, where $\eta$ denotes the normal coordinates. Then choose a $C^\infty$ symplectic chart with the same $N$-jet at $p$ as the tubular chart, so that
$$
 T(z,0)=(R_0(z),0)+O(|z|^{N+1}),\qquad
 R_0(z)_j=e^{2\pi\mathrm i\,\partial_{I_j}P_0(I)}z_j,
$$
where the second argument is $\eta$.

We next implement a Hamiltonian perturbation that changes the twist while preserving the rotation vector at $p$. Define
$H(I)=\pi\eps | I|^2$ with a small $\eps>0$, and multiply $H$ by  a smooth cut-off function  equal to 1 near $p$ and supported in a small neighborhood of $p$. Its time-1 map $h$ near $p$ is given by 
$(z,\eta)\mapsto ((e^{2\pi  i\varepsilon I_j}z_j)_{j=1}^k, \eta)$. The map $F:=h\circ T$ is $\eps$-close to $T$ in the $C^\infty$ topology and satisfies
\begin{equation}\label{eq:radial:2}
 F(z,0)=(R(z),0)+O(|z|^{N+1}),\qquad
 R(z)_j=e^{2\pi\mathrm i\,\partial_{I_j}P(I)}z_j,
\end{equation}
where
$$
 P(I)=P_0(I)+\frac{\varepsilon}{2}|I|^2,\qquad
 \nabla P(I)=\nabla P_0(I)+\varepsilon I,\qquad
 D^2P(0)=D^2P_0(0)+\varepsilon\operatorname{Id} .
$$
For all sufficiently small $\eps>0$, the Hessian $ D^2P(0)$ is invertible.

\noindent\textbf{(3) An intermediate map fixing a center disk.}
By construction, the symplectic normal space at $p$ is the symplectic orthogonal
$N_p=(E^{\c}(p))^{\omega_p}$. By symplecticity, $DT_p$ preserves both
$E^{\c}(p)$ and $N_p$. Write $\eta=(u,v)$,  and put
\begin{equation}\label{eq:radial:3}
L=DT_p|_{N_p}\colon N_p\longrightarrow N_p,\qquad
 A(z,\eta)=(R(z),L\eta),\qquad G=A^{-1}\circ F .
\end{equation}
Since the Hamiltonian $H$ in step (2) is quartic in $z$ near $p$, its time-1 map satisfies $Dh(0)=\operatorname{Id}$. Thus we have
$$
 DF(0)=\operatorname{diag}(DR(0),L)=DA(0),\qquad
 DG(0)=\operatorname{Id}.
$$

Write $(\bar x,\bar u,\bar y,\bar v)=G(x,u,y,v)$. Since
$DG(0)=\operatorname{Id}$, it is easy to see that $G$ has  a generating function $S$  of the form
\begin{equation}\label{eq:radial:4}
 S(x,u,\bar y,\bar v)=x\cdot\bar y+u\cdot\bar v+W(x,u,\bar y,\bar v),
 \qquad W(0)=0.
\end{equation}
Differentiating both sides, yields
$$
 DW(x,u,\bar y,\bar v)
  =\bigl(y-\bar y,\ v-\bar v,\ \bar x-x,\ \bar u-u\bigr).
$$
Since  $G(z,0)=(z,0)+O(|z|^{N+1})$ by \eqref{eq:radial:2} and \eqref{eq:radial:3}, we have
$$
 DW(x,0,\bar y,\bar v)
  =\bigl(y-\bar y,\ -\bar v,\ \bar x-x,\ \bar u\bigr)=O(|z|^{N+1}). 
$$
Take $C$ such that  $\|D^2W\|<C$ near 0. By the Lagrange inequality, we have 
$$
 \|DW(x,0,\bar y,0)\|
 \leq \|DW(x,0,\bar y,\bar v)\|+C|\bar v|
 =O(|z|^{N+1}).
$$
Since the map $z=(x,y)\mapsto (x,\bar y)$ fixes the origin and is a local diffeomorphism there, we have $|z|\asymp|(x,\bar y)|$ and hence
\begin{equation}\label{eq:radial:5}
DW(x,0,\bar y,0)=O(|(x,\bar y)|^{N+1}).
\end{equation}

Let $W_N$ be the degree-$N$ Taylor polynomial of $W$ at zero. By \eqref{eq:radial:5}, we have
$$
 DW_N(x,0,\bar y,0)=0 .
$$
Consider the  function $\widehat S$ defined by  \eqref{eq:radial:4} with $W_N$ in place of $W$. 
Since $D_{(x,u)}D_{(\bar y,\bar v)}\widehat S(0)=\operatorname{Id}$, it is a generating function. 
Using  $(y,v,\bar x,\bar u)=\nabla\widehat S$, one readily finds that  the   symplectic map  $\widehat G$ defined by $\hat S$ satisfies $\widehat G(x,0,y,0)=( x, 0,y,0)$, i.e. it fixes the center disk  near zero.

\noindent\textbf{(4) The approximating map.}
Take a smooth cut-off function $\chi$ supported near the origin and equal to $1$ in a neighborhood of it.
Following \cite[proof of Theorem~1.7]{BerTur:25}, define
$$
 W_t=W+\chi(\cdot/t)\bigl(W_N-W\bigr), \qquad t >0.
$$
By the choice of $W_N$, we have $\|D^j(W_t-W)\|_\infty=O(t^{N+1-j})$ for $0\leq j\leq r'+1$.
The generating functions obtained by replacing $W$ with $W_t$ in \eqref{eq:radial:4} thus give symplectic maps $G_t$
converging to $G$ in $C^{r'}$. Since $W_t=W_N$ near 0, 
$G_t(z,0)=(z,0)$. Consequently $F_t=A\circ G_t$ satisfies
\begin{equation}\label{eq:radial:6}
F_t(z,0)=(R(z),0).
\end{equation}

Recall that   $U$ is a neighborhood of $p$ such that
$U,f(U),\ldots,f^{n_p-1}(U)$ are pairwise disjoint. 
Choose the two cut-off functions so that both changes to $T$ are supported in a compact subset of $U$, and hence the maps $f\circ T^{-1}\circ F_t$ and $f$ coincide near $\partial U$.
 Set $g=f\circ T^{-1}\circ F_t$ on $U$ and $g=f$ outside $U$. 
Since $N>r'+2$,  the map $g$ is arbitrarily close to $f$ in the $C^{r'}$ topology by taking $\eps$ and $t$ sufficiently small.  Since $T_g:=g^{n_p}
=f^{n_p}\circ T^{-1}\circ F_t 
=F_t$ in a small neighborhood $V$ of $p$, we have $T_g(z,0)=(R(z),0)$ on any centered-at-$p$ disk $\mathbb D\subset \{\eta=0\}\cap V$ by \eqref{eq:radial:6}. Taking any such disk completes the proof of the lemma.

\section{Parametrization of KAM tori: Proof of Lemma~\ref{lem:kam-pair}\textup{(i)}}\label{app:kam}
We verify the conditions of \cite[Theorem~1.1]{Sha:00} and state its conclusion in the form needed in step~(5). In the notation of \cite{Sha:00} we take $\gamma=c$ and use the angle $q=2\pi\pp$.

\noindent\textbf{(1) Regularity condition.}
Choose $\lambda_*:=\lfloor\tau\rfloor+2$ and $\alpha_*:=\sqrt{5}$. Then $\lambda_*>\tau+1$ and $\alpha_*\notin\lambda_*^{-1}\Z$. Take
\begin{equation}\label{eq:kam:10}
 s:=\bigl\lfloor(\alpha_*+1)\lambda_*+\tau\bigr\rfloor+1,\qquad
 \ell:=s+4,\qquad r:=\ell+2.
\end{equation}
Thus $s>(\alpha_*+1)\lambda_*+\tau$, as required in \cite[Theorem~1.1]{Sha:00}. By the domination estimates~\eqref{eq:ext:1} and the persistence theorem~\cite[Theorem~23]{DelDelSea:08}, the graph embeddings of Corollary~\ref{cor:hatT} converge to the inclusion and the induced returns converge to $T|_{\mathbb D}$. Both convergences hold in $C^{s+2}$ on compact subsets of $\operatorname{int}\mathbb D$ as $h\to g$ in $C^r$.

\noindent\textbf{(2) Twist condition.}
Denote $\sigma:=\bigl\|(D\rho(0))^{-1}\bigr\|^{-1}$. Since $\rho$ is polynomial and inequality~\eqref{eq:kam:1} is strict on the compact cube $[0,\delta]^k$, it holds on a convex complex neighborhood of the cube. Applying the mean value inequality to $I\mapsto\rho(I)-D\rho(0)I$ gives
\begin{equation}\label{eq:kam:11}
 \tfrac34\sigma\,|I_1-I_2|
 \leq \bigl|\rho(I_1)-\rho(I_2)\bigr|
 \leq \bigl(\|D\rho(0)\|+\tfrac14\sigma\bigr)|I_1-I_2|
\end{equation}
for every pair $I_1,I_2$ in this neighborhood. Thus the frequency map $2\pi\rho$ in the angle $q$ satisfies the twist condition~\cite[(1.2)]{Sha:00} without any restriction on $|I_1-I_2|$.

In particular, $\rho$ maps $\mathcal I$ diffeomorphically onto its image. Since $\Omega\Subset\rho(\mathcal I)$, choose an open action box $\mathcal J\Subset\mathcal I$ containing $\rho^{-1}(\overline\Omega)$. In the rescaled actions~\cite[(2.3)--(2.6)]{Sha:00}, the upper bound in~\eqref{eq:kam:11} makes the frequency map $\gamma$-Lipschitz. Since $\rho(\partial\mathcal J)=\partial\rho(\mathcal J)$, points at distance less than $2$ from the boundary of the rescaled box have frequencies at distance less than $2\gamma$ from $\partial(2\pi\rho(\mathcal J))$. This gives the inclusion in~\cite[(2.7)]{Sha:00}.

\noindent\textbf{(3) Generating function.}
In the radial coordinates of Lemma~\ref{lem:radial}, choose concentric balls $V_1\Subset V_2\Subset\operatorname{int}\mathbb D$ about $p$ with $I^{-1}(\overline{\mathcal J})\subset V_1$. Denote by $V_{1,h}$ and $V_{2,h}$ the parts of $\mathbb D_h$ over $V_1$ and $V_2$, respectively. Since $T(\overline{V_1})=\overline{V_1}\subset V_2$, we have $T_h(\overline{V_{1,h}})\subset V_{2,h}$ for $h$ sufficiently close to $g$.

By step~(1), the pullback of $\omega|_{V_{2,h}}$ by the graph embedding converges in $C^{s+1}$ to $\omega|_{V_2}$. On a slightly larger ball the radial homotopy formula gives a primitive of the difference tending to zero in $C^{s+1}$. Moser's argument then gives symplectic coordinates on $V_{2,h}$ converging in $C^{s+1}$ to the original coordinates on $V_2$ (see~\cite[proof of Theorem~7.4]{Can:01}).

In these coordinates write $(I',\pp')=T_h(I,\pp)$. Since $T$ preserves the actions and $T_h\to T$ in $C^{s+1}$, the map $(I,\pp)\mapsto(I',\pp)$ is $C^{s+1}$-close to the identity on a neighborhood of $\overline{\mathcal J}\times\T^k$. Thus the new action $I'$ and the old angle $\pp$ serve as coordinates on the graph of $T_h$ over $\mathcal J\times\T^k$.

The form $\xi_h:=2\pi I\cdot d\pp$ extends to a primitive of $\omega|_{V_{2,h}}$. By Lemma~\ref{lem:exactness},
$$
 I'\cdot d\pp'-I\cdot d\pp=dS_h/(2\pi).
$$
Choose the periodic lift of $\pp'-\pp$ close to $\rho(I')$ and denote the perturbation by
$$
 F_h(I',\pp):=I'\cdot(\pp'-\pp)-S_h(I,\pp)/(2\pi)-P(I').
$$
Differentiating and using $\rho=\nabla P$ gives
\begin{equation}\label{eq:kam:12}
 \partial_{\pp}F_h=I-I',\qquad
 \partial_{I'}F_h=\pp'-\pp-\rho(I').
\end{equation}
Thus in  variables of \cite{Sha:00} the generating function in~\cite[(1.3)]{Sha:00} is $2\pi P(I')+2\pi F_h(I',q/(2\pi))$.

\noindent\textbf{(4) Smallness and prescribed frequencies.}
Normalize $F_h$ to vanish at a point of $\mathcal J\times\T^k$ independent of $h$. Since both right-hand sides of~\eqref{eq:kam:12} tend to zero in $C^{s-1}$, we have $F_h\to0$ in $C^s(\mathcal J\times\T^k)$. For fixed $c$ the scaling in~\cite[(1.5)]{Sha:00} is independent of $h$. Thus the choice of $s$ in~\eqref{eq:kam:10} gives the smallness condition~\cite[(1.7)]{Sha:00} for $h$ sufficiently $C^r$-close to $g$.

Since $\overline\Omega\subset\rho(\mathcal J)$, the distance from $2\pi\overline\Omega$ to $\partial(2\pi\rho(\mathcal J))$ exceeds $2c$ for sufficiently small $c$. For $\nu\in\Omega_{c,\tau}$ and $b\in\Z^k\setminus\{0\}$, inequality~\eqref{eq:kam:5} gives
$$
 |e^{2\pi i b\cdot\nu}-1|
 \geq 4\operatorname{dist}(b\cdot\nu,\Z)
 \geq 4c\,|b|_\infty^{-\tau}
 \geq c\left(\sum_{j=1}^k|b_j|\right)^{-\tau}.
$$
Thus $2\pi\nu$ satisfies the Diophantine condition~\cite[(1.1)]{Sha:00}, and $2\pi\Omega_{c,\tau}\subset\Omega_\gamma$ in his notation.

\begin{claim}\label{claim:shang}
Let $\mathcal J$ be as in step~(2), so that $\rho$ embeds $\overline{\mathcal J}$ and $\overline\Omega\subset\rho(\mathcal J)$. For each sufficiently small $c>0$ and every $h$ sufficiently $C^r$-close to $g$, there exist a compact set $I_\gamma\subset\mathcal J$ and Whitney $C^1$ maps
\begin{equation}\label{eq:kam:13}
 \omega_h\colon I_\gamma\to\R^k,\qquad
 \Phi_h\colon I_\gamma\times\T^k\to\mathbb D_h,\qquad
 \Omega_{c,\tau}\subset\omega_h(I_\gamma).
\end{equation}
For every $(I,\pp)\in I_\gamma\times\T^k$,
\begin{equation}\label{eq:kam:14}
 T_h\bigl(\Phi_h(I,\pp)\bigr)=\Phi_h\bigl(I,\pp+\omega_h(I)\bigr).
\end{equation}
For fixed $c$ as $h\to g$ in $C^r$, the differences $\omega_h-\rho$ and $\Phi_h-\mathrm{id}$ tend to zero in the Whitney $C^1$ norm on $I_\gamma$ and $I_\gamma\times\T^k$, respectively. Here we identify $\mathbb D_h$ with $\mathbb D$ as in~\eqref{eq:kam:7} and use the action--angle coordinates on $\mathbb D$.
\end{claim}

\begin{proof}
Apply \cite[Theorem~1.1]{Sha:00} in the symplectic coordinates of step~(3). Returning to the angle $\pp=q/(2\pi)$, denote the frequency map by $\omega_h:=\omega_\gamma/(2\pi)$ and the parametrization of the tori by $\Phi_h$. Since $\omega_\gamma$ maps $I_\gamma$ onto $\Omega_\gamma$, step~(4) gives the inclusion in~\eqref{eq:kam:13}. The conjugacy equation~\cite[(1.8)]{Sha:00} gives~\eqref{eq:kam:14}.

For fixed $c$, the rescalings in   estimate~\cite[(1.10)]{Sha:00} are independent of $h$. Taking $\beta=\alpha_*$ and using $F_h\to0$ in $C^s$ gives the asserted Whitney convergence in the symplectic coordinates. By the second paragraph of step~(3), the change from these symplectic coordinates to the action--angle coordinates used in Claim~\ref{claim:shang} tends to the identity in $C^1$. Hence in the latter coordinates $\Phi_h-\mathrm{id}$ also tends to zero in the Whitney $C^1$ norm.
\end{proof}

\par\Needspace{4\baselineskip}
\noindent\textbf{(5) Proofs of \eqref{eq:kam:7} and \eqref{eq:kam:8}.}
By the Whitney extension theorem~\cite[Theorem~2.1]{Fef:07}, the two differences in Claim~\ref{claim:shang} admit $C^1$ extensions with bounds independent of $I_\gamma$. For $\Phi_h-\mathrm{id}$ use the small periodic lift of the angular component and a fixed partition of unity in angle charts. Retaining the notation $\omega_h$ and $\Phi_h$ for the extended maps, we obtain for fixed $c$ as $h\to g$ in $C^r$
$$
 \omega_h\to\rho\quad\text{in }C^1(\overline{\mathcal J}),\qquad
 \Phi_h\to\mathrm{id}\quad\text{in }C^1(\overline{\mathcal J}\times\T^k).
$$
Since $\rho$ and the identity are embeddings of these compact sets, so are $\omega_h$ and $\Phi_h$ for $h$ sufficiently close to $g$. By compactness and the inverse function theorem, the inclusion $\overline\Omega\subset\rho(\mathcal J)$ gives $\overline\Omega\subset\omega_h(\mathcal J)$ and $\omega_h^{-1}\to\rho^{-1}$ in $C^1(\overline\Omega)$. Thus the map
\begin{equation}\label{eq:kam:15}
 K_h(\nu,\pp):=\Phi_h\bigl(\omega_h^{-1}(\nu),\pp\bigr),\qquad
 (\nu,\pp)\in\Omega\times\T^k,
\end{equation}
is a $C^1$ diffeomorphism onto its image and satisfies~\eqref{eq:kam:7}. For $\nu\in\Omega_{c,\tau}$, inclusion~\eqref{eq:kam:13} and injectivity of $\omega_h$ give $\omega_h^{-1}(\nu)\in I_\gamma$. Equation~\eqref{eq:kam:14} at this action gives~\eqref{eq:kam:8} by~\eqref{eq:kam:15}.\qed

\section{Frequency pairing: An extension of Lemma~\ref{lem:freqpair}}\label{app:connections}
Let $\Lambda$ and $g$ be as in the beginning of Section~\ref{sec:connection}.
We extend Lemma~\ref{lem:freqpair} to connections of arbitrary length in iterates of $g$, with feet in possibly different images of $\Lambda$ under $g$.

Denote $\Lambda_\pm:=g^{i_\pm}(\Lambda)$ with $0\leq i_\pm<n_p$. Define
$$
\begin{aligned}
 \mathcal L_-^{\u}&=g^{i_-}(\mathcal L^{\u}),&
 \pi_-^{\u}&=g^{i_-}\circ\pi^{\u}\circ g^{-i_-}
              \colon\mathcal L_-^{\u}\to \Lambda_-,\\
 \mathcal L_+^{\s}&=g^{i_+}(\mathcal L^{\s}),&
 \pi_+^{\s}&=g^{i_+}\circ\pi^{\s}\circ g^{-i_+}
              \colon\mathcal L_+^{\s}\to \Lambda_+.
\end{aligned}
$$
Consider an orbit segment $w,g(w),\ldots,z=g^n(w)$, $n\geq 1$, disjoint from the orbit of $\Lambda$, with $w$ and $z$ in the relative interiors of $\mathcal L_-^{\u}$ and $\mathcal L_+^{\s}$, respectively. Its feet are $q_-=\pi_-^{\u}(w)$ and $q_+=\pi_+^{\s}(z)$. For sufficiently small neighborhoods $U$ of $w$ and $V$ of $z$, set
$$
\begin{gathered}
 \Gamma=g^n(\mathcal L_-^{\u}\cap U)\cap\mathcal L_+^{\s}\cap V,\qquad
 \Theta_-=(\pi_-^{\u}\circ g^{-n})|_\Gamma,\qquad
 \Theta_+=\pi_+^{\s}|_\Gamma.
\end{gathered}
$$
Since $g$ is symplectic and preserves the stable and unstable bundles, the argument leading to \eqref{eq:fpair:4} shows that $\Theta=\Theta_+\circ\Theta_-^{-1}$ is a $C^1$ symplectic diffeomorphism from a neighborhood of $q_-$ in $\Lambda_-$ onto a neighborhood of $q_+$ in $\Lambda_+$.

The action maps on $\Lambda_\pm$ are $I_\pm=I\circ g^{-i_\pm}$. Since $T$ commutes with $g^{i_\pm}$, its frequency map in the transported coordinates is still $\rho$. If $I_\pm(q_\pm)\in\mathcal I$, the proof of Lemma~\ref{lem:freqpair} applies with $g^n$ in place of $T^j$. 
As in the proof of Lemma~\ref{lem:freqpair}, we take $h=\Phi\circ g$ with $\operatorname{supp}\Phi$ disjoint from the orbit of $\Lambda$. Since this orbit is $g$-invariant, $h=g$ on a neighborhood of it. In particular, on each $\Lambda_\pm$ we have
$$
I\circ h^{-i_\pm}=I\circ g^{-i_\pm}=I_\pm,
\qquad h^{n_p}=g^{n_p}=T.
$$
Thus the new action maps $I_\pm$ and the frequency map $\rho$ remain unchanged. The perturbation preserves both feet and satisfies $h^i(w)=g^i(w)$ for $0\leq i\leq n$. The resulting map
$$
 \mathcal{R}_h(v)=\bigl(\rho(I_-(v)),\,\rho(I_+(\Theta_h(v)))\bigr)
$$
is a local diffeomorphism at $q_-$.

\par\endgroup

\setlength{\bibsep}{5pt}
\bibliographystyle{annotate}
\bibliography{references}

\bigskip
\noindent
\begin{minipage}{\textwidth}
\small
Shanghai Center for Mathematical Sciences, Fudan University, China\\
\textit{E-mail address:} {\texttt{dongchenli@fudan.edu.cn}}
\end{minipage}

\end{document}